\documentclass[11pt,a4paper]{article}

\usepackage[margin=1in]{geometry}
\usepackage[T1]{fontenc}
\usepackage[utf8]{inputenc}
\usepackage{lmodern}
\usepackage{microtype}
\usepackage{setspace}
\usepackage{amsmath,amssymb,amsthm,mathtools}
\usepackage{bm}
\usepackage{mathrsfs}
\newcommand{\dd}{\mathop{}\!\mathrm{d}}
\usepackage{enumitem}
\usepackage{graphicx}
\usepackage{booktabs}
\usepackage{xcolor}
\usepackage[colorlinks=true,linkcolor=blue!55!black,
citecolor=blue!55!black,urlcolor=blue!55!black]{hyperref}
\allowdisplaybreaks[1]

\numberwithin{equation}{section}
\theoremstyle{plain}
\newtheorem{theorem}{Theorem}[section]
\newtheorem{lemma}[theorem]{Lemma}
\newtheorem{proposition}[theorem]{Proposition}
\newtheorem{corollary}[theorem]{Corollary}

\theoremstyle{definition}
\newtheorem{assumption}[theorem]{Assumption}

\newtheorem{example}[theorem]{Example}

\theoremstyle{remark}
\newtheorem{remark}[theorem]{Remark}

\title{Dynamic Programming and Near-Optimal Feedback Control for Hawkes Jump-Diffusions %
\thanks{Supported in part by the National Natural Science Foundation of China
under Grants 12361029 and 12071031.}}
\author{
Jun Li\(^{1}\)\thanks{Corresponding author:
\texttt{junli@lut.edu.cn}.}, Chun Wang\(^{1}\), and Fubao Xi\(^{2}\)\\[1ex]
\small \(^{1}\)Department of Applied Mathematics, Lanzhou University of Technology,\\
\small	 Lanzhou 730050, China\\
\small \(^{2}\)Frontier Interdisciplinary Domain, Beijing Institute of Technology,\\
\small Zhuhai  519088, China
}
\date{}
\begin{document}
\maketitle

\begin{abstract}
We study a finite-horizon cost minimization problem for a controlled
jump-diffusion driven by a Brownian motion and a marked Hawkes
random measure with an exponential excitation kernel. Under bounded
continuous running and terminal costs, we establish joint continuity
of the value function and a dynamic programming principle for
arbitrary families of control-dependent stopping times. We impose
neither moment conditions on the mark envelope nor a subcriticality
condition on the Hawkes process. Our approach combines mark
truncation, intensity localization and coupling, while preserving
the Hawkes intensity and arrival times under truncation.
Moreover, we establish the existence of optimal feedback controls
on each deterministic sampling grid and locally uniform convergence
of the grid value functions in the initial state and intensity at
each fixed initial time. We further construct near-optimal feedback
controls for the original problem from optimal feedbacks for the
truncated grid problems. A coupling of the two closed-loop systems
yields a performance bound separating the truncation and grid
approximation errors. A heavy-tailed example illustrates convergence
of the costs even when neither the terminal state nor its truncation
error has a finite first moment.
\end{abstract}



\setcounter{section}{0}

\section{Introduction}
\label{sec:introduction}

Brownian motion and L\'evy processes are widely used to model random
disturbances in stochastic control systems. The resulting theory of
dynamic programming and feedback control is well developed;
see~\cite{FlemingSoner2006,Pham2009,OksendalSulem2019}
and the references therein. In many applications, however, a shock
changes not only the state but also the likelihood of subsequent
shocks. Examples include financial contagion
\cite{AitSahaliaCachoDiazLaeven2015,AitSahaliaHurd2016} and the
management of natural resources under clustered catastrophes and
extreme rainfall~\cite{GaigiLyVathScotti2025,DiGirolamiEtAl2026}.
Hawkes processes~\cite{Hawkes1971,HawkesOakes1974} capture such
self-excitation; see~\cite{BremaudMassoulie1996,Bacry2015,Cui2020}
for stability, applications and moment estimates. For an exponential
kernel, the current intensity can be incorporated into the state,
leading to a Markovian formulation.

Early studies of stochastic control with jumps include
Pragarauskas~\cite{Pragarauskas1978} and Ishikawa~\cite{Ishikawa2004}.
Pham~\cite{Pham1998} studies combined control and stopping for
jump-diffusions through a viscosity solution approach.
Bouchard and Touzi~\cite{BouchardTouzi2011} introduce a weak form
of the dynamic programming principle (DPP), while Chen and
Guo~\cite{ChenGuo2013} consider finite-horizon impulse control. For regime-switching
jump-diffusions, maximum principles and dynamic programming are
studied in~\cite{ZhangElliottSiu2012} and
\cite{AzevedoPinheiroWeber2014}, respectively.
Song et al.~\cite{SongYinZhu2012} and Song and Zhu~\cite{SongZhu2016}
investigate constrained switching and singular control problems.
Further developments include recursive control
\cite{LiuWei2026,MoonBasar2022} and state- and control-path
dependence~\cite{Moon2022}.

Recent work addresses stochastic control under self-exciting noise.
Bensoussan and Chevalier-Roignant~\cite{BensoussanChevalierRoignant2024}
present a continuous-control framework for Hawkes jump-diffusions.
Their verification theorem (Section~5.2) uses square-integrability
bounds on the jump coefficient, nondegeneracy of the diffusion and
regularity of the minimizing selector.
Ga\"igi, Ly Vath and Scotti~\cite{GaigiLyVathScotti2025} study
singular harvesting under clustered catastrophes, while
Di Girolami et al.~\cite{DiGirolamiEtAl2026} use weak dynamic
programming for constrained switching under self-exciting rainfall.
Eyjolfsson and Dahl~\cite{EyjolfssonDahl2026} establish a sufficient
maximum principle for self-exciting systems, and Sakhanda and
Ricalde-Guerrero~\cite{SakhandaRicaldeGuerrero2026} consider Poisson
approximation of a marked Hawkes control problem in a small-excitation
regime. In contrast, we study regular control at a fixed excitation
strength, with possibly degenerate diffusion and marks for which the
state need not have a finite first moment.

For heavy-tailed L\'evy noise, Z\u{a}linescu~\cite{Zalinescu2011}
studies combined control and stopping for jump-diffusions with
infinite variance, including those driven by symmetric stable processes.
Goldys and Wu~\cite{GoldysWu2016} establish a DPP without requiring
moments of the original state process. Their approach combines
large-jump truncation, moment estimates for the truncated system
and comparison of bounded costs. Bondi and Priola~\cite{BondiPriola2024}
develop another approach based on regular stochastic flows and step
controls. Our analysis draws on both approaches, but the self-exciting
mechanism introduces additional difficulties.

Under a common Poisson embedding, Hawkes processes with different
initial intensities may have unmatched arrivals
\cite{DelattreFournierHoffmann2016}. Moreover, the embedded intensity
coefficient is not Lipschitz in the squared-integral sense under
nonzero excitation. We derive an explicit expression for the survival
probability of the first unmatched arrival and estimate the state
differences under common arrivals separately. Even bounded mark
envelopes do not guarantee finite state moments under repeated
multiplicative jumps. We therefore combine localization of the
intensity with truncation of the state jump coefficient, leaving
the Hawkes arrival process unchanged.

Under bounded continuous costs, the truncation error is controlled
by the probability of an excluded mark. We establish joint continuity
of the value function in the initial time, state and intensity.
Conditioning on the past noise and restarting from the current state
and intensity yield the deterministic-time DPP. A submartingale
argument then extends the DPP to arbitrary families of
control-dependent stopping times.

We also consider sampled-state feedback control.
Discrete-time reductions of jump Markov control problems go back to
Yushkevich~\cite{Yushkevich1980}. For controlled diffusions,
Krylov~\cite{Krylov1999} and Jakobsen, Picarelli and Reisinger
\cite{JakobsenPicarelliReisinger2019} obtain quantitative approximation
results for piecewise constant policies.
Bonnans, Gianatti and Silva~\cite{BonnansGianattiSilva2019}
establish locally uniform convergence of discretized value functions
and asymptotic optimality of discrete-time feedback controls.
Related work concerns finite Markov decision process approximations
\cite{BayraktarKara2023}, discrete execution of relaxed policies
\cite{JiaOuyangZhang2026} and the performance of policies designed
for approximate models~\cite{KaraRaginskyYuksel2022}.
Unlike the discrete-time approximation of Hawkes risk processes
in~\cite{KhabouCoutin2026}, we restrict the control update times
while retaining the continuous-time dynamics.

We prove the existence of optimal feedback controls on each
deterministic grid and locally uniform convergence of the grid value
functions in the initial state and intensity at each fixed initial
time. A further difficulty arises when transferring a feedback from
the truncated problem to the original system: the same measurable
selector may generate different control processes. Hence a cost
comparison under a common open-loop control is insufficient.
We couple the two closed-loop systems up to the first excluded mark
and obtain a performance bound separating the truncation and grid
approximation errors. Consequently, the optimal feedbacks for the
truncated grid problems are asymptotically optimal in the original
system, without requiring continuity of the selectors. Our results
require neither moment assumptions on the mark envelope nor a
subcriticality condition.

The remainder of the paper is organized as follows.
Section~\ref{sec:formulation} presents the model and preliminary
estimates. Section~\ref{sec:approximation-continuity} studies
truncation and continuity, and Section~\ref{sec:dpp} establishes
the DPP. Section~\ref{sec:feedback-approximation} concerns control
approximation and near-optimal feedbacks.
Section~\ref{sec:heavy-tailed-example} presents a heavy-tailed example.

\section{Problem Formulation and Preliminary Results}
\label{sec:formulation}

Fix a deterministic terminal time $T>0$. Throughout this paper, write $\mathbb R^+:=(0,+\infty)$. Unless otherwise stated,
$0\leq s\leq t\leq T$, with $s$ denoting the initial time.
The letter $C$ denotes a generic positive constant whose value
may change from line to line. Its dependence on specific
parameters will be indicated when necessary. For a topological space
$D$, $C_b(D)$ denotes the space of bounded continuous real-valued
functions on $D$ with the supremum norm $\|\cdot\|_\infty$.

\subsection{The Hawkes process}
\label{subsec:hawkes}

Let $E$ be a Polish space with its Borel $\sigma$-field
$\mathcal E$ and let $m$ be a probability measure on
$(E,\mathcal E)$. On a canonical product probability space
$(\Omega,\mathcal F,\mathbb P)$, let $W$ be a $d$-dimensional
Brownian motion and $\Pi$ an independent Poisson random
measure on $[0,\infty)\times E\times\mathbb R^+$ with intensity
$\dd t\,m(\dd z)\,\dd\theta$. Here $z\in E$ denotes a mark and
$\theta\in\mathbb R^+$ is the auxiliary coordinate used in
the Poisson embedding.

For each deterministic $s\in[0,T]$, let
$\mathbb F^{s,\mathrm{raw}}=(\mathcal F_t^{s,\mathrm{raw}})_{t\geq s}$
be the raw filtration generated by $W_r-W_s$ and
$\Pi((s,r]\times A\times A_\theta)$, $s\leq r\leq t$,
where $A\in\mathcal E$ and $A_\theta\subset\mathbb R^+$ is
Borel with finite Lebesgue measure. Let
$\mathbb F^s=(\mathcal F_t^s)_{t\geq s}$ denote its usual augmentation.

Fix $s\in[0,T]$ and $\lambda>0$. Consider a simple linear Hawkes
process with exponential excitation kernel $\beta e^{-\alpha r}$,
$r>0$, as in~\cite[Section~3.1]{BensoussanChevalierRoignant2024}.
We construct the marked arrival measure and its intensity on
the common Poisson space as follows
(see~\cite[Section~2]{DelattreFournierHoffmann2016}):
\begin{equation}
\label{eq:hawkes-model}
\begin{aligned}
    N(\dd t,\dd z)
    &=\int_0^\infty
    \mathbf{1}_{\{\theta\leq\Lambda_{t-}\}}
    \Pi(\dd t,\dd z,\dd\theta),\\
    N_t&=N((s,t]\times E),\quad N_s=0,\\
    \dd\Lambda_t
    &=\alpha(\lambda_\infty-\Lambda_{t-})\,\dd t
    +\beta\,\dd N_t,\quad \Lambda_s=\lambda,
\end{aligned}
\end{equation}
where $\alpha,\lambda_\infty>0$ and $\beta\geq0$.
The intensity increases by $\beta$ at each arrival, independently
of its mark. The arrival mechanism is not controlled. When necessary,
we write $\Lambda^{s,\lambda}$ and $N^{s,\lambda}$ to specify
the initial data. Processes starting from different initial
intensities are constructed using the same $\Pi$.

\begin{proposition}[Well-posedness and moment estimates]
\label{prop:intensity-construction}
For each $s\in[0,T]$ and $\lambda>0$, equation~\eqref{eq:hawkes-model}
has a pathwise unique nonexplosive strong solution. Its marked compensator is
\begin{equation}
\label{eq:hawkes-compensator}
    \nu(\dd t,\dd z)=\Lambda_{t-}m(\dd z)\,\dd t.
\end{equation}
Its intensity satisfies, for $s\leq t\leq T$,
\begin{equation}
\begin{aligned}
\label{eq:intensity-explicit}
    \Lambda_t
    &=e^{-\alpha(t-s)}\lambda
    +\lambda_\infty(1-e^{-\alpha(t-s)})
    +\beta\int_{(s,t]}e^{-\alpha(t-r)}\,\dd N_r,\\
    0<\lambda\wedge\lambda_\infty
    &\leq\Lambda_t
    \leq\lambda+\lambda_\infty+\beta N_t.
\end{aligned}
\end{equation}
For every $p\geq1$,
\begin{equation}
\label{eq:intensity-moments}
 \mathbb E N_T^p
 +\mathbb E\sup_{s\leq t\leq T}\Lambda_t^p
 +\mathbb E\left(\int_s^T\Lambda_r\,\dd r\right)^p
\leq C(1+\lambda^p).
\end{equation}
Here $C$ is independent of $s$ and $\lambda$.
\end{proposition}

\begin{proof}
Interlacing the deterministic intensity evolution and successive
accepted arrivals yields a pathwise unique strong solution up to explosion. The explicit
representation in~\eqref{eq:intensity-explicit} follows from the
linear intensity equation.

Let $S_k=\inf\{t\in(s,T]:N_t\geq k\}$ for $k\geq1$, with
$\inf\varnothing=\infty$. For $p\geq1$ and $j\geq0$,
$(2+j)^p-(1+j)^p\leq C(1+j)^{p-1}$, and Young's
inequality yields
$(\lambda+\lambda_\infty+\beta j)(1+j)^{p-1}
\leq C(1+\lambda^p+(1+j)^p)$ for $p>1$.
The same bound holds directly for $p=1$.
Applying the jump formula and the compensation formula for $\Pi$
in~\eqref{eq:hawkes-model}, together with~\eqref{eq:intensity-explicit},
we obtain
\begin{align*}
 &\mathbb E(1+N_{t\wedge S_k})^p\\
 &=1+\mathbb E\int_s^t\mathbf1_{\{r\leq S_k\}}
 \Lambda_{r-}\big[(2+N_{r-})^p-(1+N_{r-})^p\big]\,\dd r\\
 &\leq1+C\mathbb E\int_s^t\mathbf1_{\{r\leq S_k\}}
 (\lambda+\lambda_\infty+\beta N_{r-})(1+N_{r-})^{p-1}\,\dd r\\
 &\leq1+C(t-s)(1+\lambda^p)
 +C\int_s^t\mathbb E(1+N_{r\wedge S_k})^p\,\dd r\\
 &\leq C(1+\lambda^p),
\end{align*}
where the last step uses Gronwall's inequality, with $C$
independent of $k,s$ and $\lambda$. In particular, taking $p=1$,
\[
    \mathbb P(S_k\leq T)
    \leq
    \frac{\mathbb E(1+N_{T\wedge S_k})}{1+k}
    \leq\frac{C(1+\lambda)}{1+k}
    \longrightarrow0.
\]
This rules out explosion. Fatou's lemma yields
$\mathbb E N_T^p\leq C(1+\lambda^p)$. Since
$\sup_{s\leq t\leq T}\Lambda_t\leq
\lambda+\lambda_\infty+\beta N_T$ and
$\int_s^T\Lambda_r\,\dd r\leq T\sup_{s\leq r\leq T}\Lambda_r$,
we obtain~\eqref{eq:intensity-moments}.

For any nonnegative $\mathbb F^s$-predictable integrand
$\Phi_t(z)$, the representation~\eqref{eq:hawkes-model} allows
us to write, with the compensation formula for $\Pi$,
\begin{equation}
\label{eq:hawkes-compensation-formula}
\begin{aligned}
    &\mathbb E\int_s^T\int_E\Phi_t(z)N(\dd t,\dd z)\\
    &\quad=\mathbb E\int_s^T\int_E\int_0^\infty
    \Phi_t(z)\mathbf{1}_{\{\theta\leq\Lambda_{t-}\}}
    \Pi(\dd t,\dd z,\dd\theta)\\
    &\quad=\mathbb E\int_s^T\int_E\int_0^\infty
    \Phi_t(z)\mathbf{1}_{\{\theta\leq\Lambda_{t-}\}}
    \,\dd\theta\,m(\dd z)\,\dd t\\
    &\quad=\mathbb E\int_s^T\Lambda_{t-}
    \int_E\Phi_t(z)m(\dd z)\,\dd t.
\end{aligned}
\end{equation}

\end{proof}

Let $Z_j$ be the mark at $S_j$ for $1\leq j\leq N_T$. On $(s,T]\times E$,
$N(\dd t,\dd z)=\sum_{j=1}^{N_T}\delta_{(S_j,Z_j)}(\dd t,\dd z)$.
Acceptance in~\eqref{eq:hawkes-model} depends only on the time and
height coordinates of $\Pi$. Thus, given $(N_t)_{s\leq t\leq T}$,
the marks $Z_1,\ldots,Z_{N_T}$ are independent with common law $m$.
Moreover, $W$ is independent of the marked Hawkes process.

In particular,
$M_t^N=N_t-\int_s^t\Lambda_r\,\dd r$
is a square-integrable martingale, with
$[M^N]_t=N_t,\; \langle M^N\rangle_t=\int_s^t\Lambda_r\,\dd r.$

Note that the finite-horizon estimates in
\eqref{eq:intensity-moments} require neither the subcriticality
condition $\beta<\alpha$ nor any moment condition on the marks.

\subsection{Coupling and intensity stability}
\label{subsec:intensity-coupling}

\begin{lemma}
\label{lem:intensity-stability}
Let $\Lambda=\Lambda^{s,\lambda}$ and $\widehat\Lambda=\Lambda^{s,\mu}$
solve~\eqref{eq:hawkes-model} driven by the same $\Pi$, with $\lambda,\mu>0$.
Then
\[
 \lambda\leq\mu\quad\Longrightarrow\quad
 \mathbb P\bigl(\Lambda_r\leq\widehat\Lambda_r
                   \text{ for all }r\in[s,T]\bigr)=1.
\]
For $s\leq t\leq T$,
\begin{equation}
 \mathbb E|\Lambda_t-\widehat\Lambda_t|
 =e^{(\beta-\alpha)(t-s)}|\lambda-\mu|,
 \label{eq:intensity-first-difference}
\end{equation}
and, for every $p\geq2$,
\begin{equation}
 \mathbb E\sup_{s\leq r\leq t}
 |\Lambda_r-\widehat\Lambda_r|^p
 \leq C\bigl(|\lambda-\mu|^p+|\lambda-\mu|\bigr).
 \label{eq:intensity-stability}
\end{equation}
The count of unmatched arrivals has predictable rate
$|\Lambda_{t-}-\widehat\Lambda_{t-}|$.
\end{lemma}

\begin{proof}
Suppose $\lambda\geq\mu$. Between arrivals the difference
decays at rate $\alpha$; a common arrival leaves the difference
unchanged, whereas an unmatched arrival increases only the
larger intensity by $\beta$. Hence the initial order is preserved.
The other ordering follows by interchanging the two systems. Put
\[
 N_t^{\mathrm{diff}}=\int_{(s,t]\times E\times\mathbb R^+}
 \left|\mathbf1_{\{\theta\leq\Lambda_{r-}\}}
       -\mathbf1_{\{\theta\leq\widehat\Lambda_{r-}\}}\right|
 \Pi(\dd r,\dd z,\dd\theta).
\]
The compensator of $N^{\mathrm{diff}}$ is
\[
 \int_s^t\int_0^\infty
 \left|\mathbf1_{\{\theta\leq\Lambda_{r-}\}}
 -\mathbf1_{\{\theta\leq\widehat\Lambda_{r-}\}}\right|
 \,\dd\theta\,\dd r
 =\int_s^t|\Lambda_{r-}-\widehat\Lambda_{r-}|\,\dd r.
\]
Subtracting the intensity equations, we obtain
\begin{equation}
\label{eq:intensity-difference-equation}
 |\Lambda_t-\widehat\Lambda_t|
 =|\lambda-\mu|-\alpha\int_s^t|\Lambda_r-\widehat\Lambda_r|\,\dd r
 +\beta N_t^{\mathrm{diff}} .
\end{equation}
In view of~\eqref{eq:intensity-moments}, we can take expectations:
\[
 \mathbb E|\Lambda_t-\widehat\Lambda_t|
 =|\lambda-\mu|+(\beta-\alpha)\int_s^t
       \mathbb E|\Lambda_r-\widehat\Lambda_r|\,\dd r.
\]
Solving this equation proves~\eqref{eq:intensity-first-difference}.

For $p\geq2$, integrability follows from~\eqref{eq:intensity-moments}. Applying
It\^o's formula and compensation, with
$v((v+\beta)^p-v^p)\leq C(v+v^p)$ for $v\geq0$, we deduce
\begin{align}
 &\mathbb E|\Lambda_t-\widehat\Lambda_t|^p\notag\\
 &=|\lambda-\mu|^p-p\alpha\int_s^t
                  \mathbb E|\Lambda_r-\widehat\Lambda_r|^p\,\dd r\notag\\
 &\quad+\mathbb E\int_s^t|\Lambda_{r-}-\widehat\Lambda_{r-}|
 \left[(|\Lambda_{r-}-\widehat\Lambda_{r-}|+\beta)^p
       -|\Lambda_{r-}-\widehat\Lambda_{r-}|^p\right]\,\dd r\notag\\
 &\leq|\lambda-\mu|^p+
 C\int_s^t\left(\mathbb E|\Lambda_r-\widehat\Lambda_r|
 +\mathbb E|\Lambda_r-\widehat\Lambda_r|^p\right)\dd r\notag\\
 &\leq C(|\lambda-\mu|^p+|\lambda-\mu|),
 \label{eq:coupling-fixed-time}
\end{align}
where the last inequality uses~\eqref{eq:intensity-first-difference}
and Gronwall's inequality.

Set
$M_t^{\mathrm{diff}}=N_t^{\mathrm{diff}}-\int_s^t|\Lambda_{r-}-\widehat\Lambda_{r-}|\,\dd r.$
The compensated Poisson maximal inequality and H\"older's
inequality, with $v^{p/2}\leq v+v^p$, give
\begin{equation}
\label{eq:coupling-martingale-maximal}
\begin{aligned}
 \mathbb E\sup_{s\leq q\leq t}|M_q^{\mathrm{diff}}|^p
 &\leq C\mathbb E\left(\int_s^t|\Lambda_r-\widehat\Lambda_r|\,\dd r\right)^{p/2}
 +C\int_s^t\mathbb E|\Lambda_r-\widehat\Lambda_r|\,\dd r\\
 &\leq C\int_s^t\left(\mathbb E|\Lambda_r-\widehat\Lambda_r|
            +\mathbb E|\Lambda_r-\widehat\Lambda_r|^p\right)\dd r\\
 &\leq C(|\lambda-\mu|^p+|\lambda-\mu|).
\end{aligned}
\end{equation}
Finally, substituting $N_t^{\mathrm{diff}}=M_t^{\mathrm{diff}}+\int_s^t|\Lambda_{r-}-\widehat\Lambda_{r-}|\dd r$
in~\eqref{eq:intensity-difference-equation}, we conclude that
\[
\begin{aligned}
 \mathbb E\sup_{s\leq q\leq t}|\Lambda_q-\widehat\Lambda_q|^p
 &\leq C|\lambda-\mu|^p+
 C\int_s^t\mathbb E|\Lambda_r-\widehat\Lambda_r|^p\,\dd r
 +C\mathbb E\sup_{s\leq q\leq t}|M_q^{\mathrm{diff}}|^p\\
 &\leq C(|\lambda-\mu|^p+|\lambda-\mu|)
\end{aligned}
\]
by~\eqref{eq:coupling-fixed-time} and~\eqref{eq:coupling-martingale-maximal}.
\end{proof}

\begin{lemma}
\label{lem:first-unmatched-arrival}
For $\lambda,\mu>0$, let $\Lambda=\Lambda^{s,\lambda}$ and
$\widehat\Lambda=\Lambda^{s,\mu}$ be coupled as in Lemma~\ref{lem:intensity-stability}.
Write $N_t^{\mathrm{diff}}$ for the number of unmatched arrivals on $(s,t]$ and set
$\zeta=\inf\{t\in(s,T]:N_t^{\mathrm{diff}}\geq1\}$, with $\inf\varnothing=\infty$.
Then, for $s\leq t\leq T$,
\begin{equation}
\label{eq:first-unmatched-survival}
\mathbb P(\zeta>t)
=\exp\left\{-\frac{|\lambda-\mu|}{\alpha}
             (1-e^{-\alpha(t-s)})\right\}.
\end{equation}
In particular,
\begin{equation}
\label{eq:first-unmatched-bound}
\mathbb P(\zeta\leq t)
\leq \frac{1-e^{-\alpha(t-s)}}{\alpha}|\lambda-\mu|.
\end{equation}
On $\{\zeta>t\}$, the two marked arrival measures agree on
$(s,t]\times E$, and
\begin{equation}
\label{eq:intensity-before-unmatched}
|\Lambda_r-\widehat\Lambda_r|
=e^{-\alpha(r-s)}|\lambda-\mu|,
\quad s\leq r\leq t.
\end{equation}
\end{lemma}

\begin{proof}
On $\{r\leq\zeta\}$, $r>s$, equation~\eqref{eq:intensity-difference-equation}
at the left limit gives
$|\Lambda_{r-}-\widehat\Lambda_{r-}| =e^{-\alpha(r-s)}|\lambda-\mu|.$
Compensating $N^{\mathrm{diff}}$ against the predictable indicator $\mathbf1_{\{r\leq\zeta\}}$, we obtain
\[
\begin{aligned}
 \mathbb P(\zeta\leq t)
 &=\mathbb E N_{t\wedge\zeta}^{\mathrm{diff}}\\
 &=\mathbb E\int_s^t\mathbf1_{\{r\leq\zeta\}}
      |\Lambda_{r-}-\widehat\Lambda_{r-}|\,\dd r\\
 &=|\lambda-\mu|\int_s^t e^{-\alpha(r-s)}
           \mathbb P(\zeta\geq r)\,\dd r .
\end{aligned}
\]
The right-hand side is continuous in $t$, and $\zeta>s$ almost
surely. With $F(t)=\mathbb P(\zeta>t)$,
\[
 F(t)=1-|\lambda-\mu|\int_s^t e^{-\alpha(r-s)}F(r)\,\dd r,
 \quad F(s)=1.
\]
Hence
\[
 F'(t)=-|\lambda-\mu|e^{-\alpha(t-s)}F(t),\quad
 F(t)=\exp\left\{-\frac{|\lambda-\mu|}{\alpha}
                  (1-e^{-\alpha(t-s)})\right\}.
\]
This proves~\eqref{eq:first-unmatched-survival}. The bound
\eqref{eq:first-unmatched-bound} follows from $1-e^{-v}\leq v$.
On $\{\zeta>t\}$ the arrivals coincide, and solving
\eqref{eq:intensity-difference-equation} on $[s,t]$
gives~\eqref{eq:intensity-before-unmatched}.
\end{proof}

\begin{corollary}[Sharpness of the intensity estimate]
\label{cor:intensity-stability-sharp}
Consider the coupling in Lemma~\ref{lem:intensity-stability}.
Suppose $\beta>0$ and $s<T$. For every $p\geq2$, there are
constants $0<c_1\leq c_2<\infty$ such that, whenever
$0<|\lambda-\mu|\leq1$,
\begin{equation}
\label{eq:intensity-stability-sharp}
 c_1|\lambda-\mu|
 \leq \mathbb E\sup_{s\leq r\leq T}
       |\Lambda_r-\widehat\Lambda_r|^p
 \leq c_2|\lambda-\mu|.
\end{equation}
\end{corollary}

\begin{proof}
According to~\eqref{eq:intensity-difference-equation} and
\eqref{eq:intensity-before-unmatched}, on $\{\zeta\leq T\}$ the difference
at the first unmatched arrival satisfies
$|\Lambda_\zeta-\widehat\Lambda_\zeta| =e^{-\alpha(\zeta-s)}|\lambda-\mu|+\beta\geq\beta.$
With $a=(1-e^{-\alpha(T-s)})/\alpha>0$ and~\eqref{eq:first-unmatched-survival}, we deduce
\[
\begin{aligned}
 \mathbb E\sup_{s\leq r\leq T}
       |\Lambda_r-\widehat\Lambda_r|^p
 &\geq\beta^p\mathbb P(\zeta\leq T)\\
 &=\beta^p(1-e^{-a|\lambda-\mu|})\\
 &\geq\beta^pa e^{-a}|\lambda-\mu|,
 \quad |\lambda-\mu|\leq1.
\end{aligned}
\]
The upper bound follows from~\eqref{eq:intensity-stability}
and $|\lambda-\mu|^p\leq|\lambda-\mu|$.
\end{proof}

When $\beta=0$, the intensity difference is deterministic:
$|\Lambda_t-\widehat\Lambda_t|=e^{-\alpha(t-s)}|\lambda-\mu|$.

\begin{remark}
The linear dependence on $|\lambda-\mu|$ in~\eqref{eq:intensity-stability-sharp}
in Corollary~\ref{cor:intensity-stability-sharp} is also reflected in
the following identity for the thinning coefficient:
\[
\int_0^\infty
|\mathbf1_{\{\theta\leq\lambda\}}-
 \mathbf1_{\{\theta\leq\mu\}}|^2\,\dd\theta=|\lambda-\mu|.
\]
In particular, when $\beta>0$, the embedded intensity jump
coefficient is not Lipschitz in the usual squared-integral sense
with respect to the intensity.
Lemma~\ref{lem:first-unmatched-arrival} separates the effect of
different arrival times from the stability of the state
under common arrivals. This distinction will be used in Section~\ref{sec:approximation-continuity}.
\end{remark}

\subsection{The controlled state equation}
\label{subsec:control-formulation}

Let $U$ be a nonempty compact metric space. We denote by
$\mathcal U_s$ the set of $\mathbb F^s$-predictable $U$-valued
processes on $[s,T]$,
identified up to $\dd t\otimes\mathbb P$-almost everywhere equality.
The usual augmentation of the Brownian--Poisson natural filtration
agrees at each deterministic time with its completion. We may therefore
choose raw predictable representatives of controls modulo
$\dd t\otimes\mathbb P$-null sets, first for predictable rectangles and
then for general predictable processes. The symbols $|\cdot|$ and
$\|\cdot\|_{\mathrm{HS}}$ denote the Euclidean and Hilbert--Schmidt
norms, respectively.

For $(s,x,\lambda)\in[0,T]\times\mathbb R^n\times\mathbb R^+$
and $u\in\mathcal U_s$, consider the following controlled
jump-diffusion:
\begin{equation}
 \dd X_t=g(t,X_{t-},u_t)\,\dd t
       +\sigma(t,X_{t-},u_t)\,\dd W_t
       +\int_E\gamma(t,X_{t-},u_t,z)\,N(\dd t,\dd z),
 \quad X_s=x.
\label{eq:state-equation}
\end{equation}

We impose the following conditions on the coefficients.

\begin{assumption}
\label{ass:state-coefficients}
\begin{enumerate}[label=(\roman*)]
\item $g\in C([0,T]\times\mathbb R^n\times U;\mathbb R^n)$ and
$\sigma\in C([0,T]\times\mathbb R^n\times U;\mathbb R^{n\times d})$.
There exists $L>0$ such that, for all $(t,u)\in[0,T]\times U$
and $x,x'\in\mathbb R^n$,
\begin{equation}
\begin{aligned}
 |g(t,x,u)|+\|\sigma(t,x,u)\|_{\mathrm{HS}}
 &\leq L(1+|x|),\\
 |g(t,x,u)-g(t,x',u)|
 +\|\sigma(t,x,u)-\sigma(t,x',u)\|_{\mathrm{HS}}
 &\leq L|x-x'|.
\end{aligned}
\label{eq:continuous-coefficients}
\end{equation}
\item $\gamma:[0,T]\times\mathbb R^n\times U\times E\to\mathbb R^n$
is Borel measurable. There exist a Borel function $\rho:E\to[0,\infty)$
and $E_0\in\mathcal E$ with $m(E_0)=0$ such that, for every
$z\in E\setminus E_0$,
$\gamma(\cdot,\cdot,\cdot,z)\in C([0,T]\times\mathbb R^n\times U;\mathbb R^n)$
and, for all $(t,u)\in[0,T]\times U$ and $x,x'\in\mathbb R^n$,
\begin{equation}
\begin{aligned}
 |\gamma(t,x,u,z)|&\leq\rho(z)(1+|x|),\\
 |\gamma(t,x,u,z)-\gamma(t,x',u,z)|
 &\leq\rho(z)|x-x'|.
\end{aligned}
\label{eq:jump-coefficient}
\end{equation}
\end{enumerate}
\end{assumption}

No integrability condition is imposed on $\rho$. Without loss of
generality, we set $\gamma$ and $\rho$ to zero on $E_0$ in
Assumption~\ref{ass:state-coefficients}(ii).

\begin{proposition}[Well-posedness of the controlled state]
\label{prop:state-wellposedness}
Under Assumption~\ref{ass:state-coefficients}, for each
$(s,x,\lambda)\in[0,T]\times\mathbb R^n\times\mathbb R^+$ and
$u\in\mathcal U_s$, equation~\eqref{eq:state-equation} has a
pathwise unique nonexplosive strong solution with c\`adl\`ag paths.
Its jump integral is a finite sum almost surely.
\end{proposition}

\begin{proof}
Proposition~\ref{prop:intensity-construction} gives $N_T<\infty$ almost surely.
Moreover, taking $\Phi$ to be the indicator of the exceptional
$m$-null set in~\eqref{eq:hawkes-compensation-formula}, we see
that the accepted marks avoid that set almost surely.

Set $S_0=s$ and $X_s=x$. On
$\{S_j\leq T\}$, given the finite $\mathcal F_{S_j}^s$-measurable
initial value $X_{S_j}$, solve
\[
    \dd Y_t^j=g(t,Y_t^j,u_t)\,\dd t+\sigma(t,Y_t^j,u_t)\,\dd W_t,
    \quad Y_{S_j}^j=X_{S_j}.
\]
Under the Lipschitz and linear growth bounds, we have a unique
continuous strong solution, localizing the random initial
value on $\{|X_{S_j}|\le k\}$. Put $X_t=Y_t^j$ for
$S_j\le t<S_{j+1}$, $t\le T$. If $S_{j+1}\le T$, set
$X_{S_{j+1}} =Y^j_{S_{j+1}} +\gamma(S_{j+1},Y^j_{S_{j+1}},u_{S_{j+1}},Z_{j+1}).$
The update is finite almost surely due to the finiteness of $\rho(Z_{j+1})$.

Summing over the successive intervals, we recover
\eqref{eq:state-equation}, with jump integral
\[
    \sum_{j=1}^{N_t}\gamma(S_j,X_{S_j-},u_{S_j},Z_j),
    \quad s\le t\le T.
\]
Induction using diffusion uniqueness and the jump update establishes pathwise uniqueness. The resulting path is c\`adl\`ag on $[s,T]$ and
hence bounded there almost surely.
\end{proof}

The identification of controls modulo $\dd t\otimes\mathbb P$-null
sets is consistent with the state equation. If $u=v$ in this
sense, then~\eqref{eq:hawkes-compensation-formula} gives
\[
 \mathbb E\int_s^T\int_E
 \mathbf1_{\{u_t\ne v_t\}}N(\dd t,\dd z)
 =\mathbb E\int_s^T\Lambda_{t-}
 \mathbf1_{\{u_t\ne v_t\}}\,\dd t=0.
\]
In particular, the predictable representatives agree at all accepted
arrivals almost surely. The drift and Brownian integrals are
unchanged, so pathwise uniqueness identifies the states.

For $(x,\lambda)\in\mathbb R^n\times\mathbb R^+$,
the augmented state process is
$(X_t^{s,x,\lambda;u},\Lambda_t^{s,\lambda})$, $s\leq t\leq T$.
When the initial data are fixed, we write $X_t^u$ and
$\Lambda_t$; we also omit $u$ when the control is clear.
The current intensity is part of the state because it determines
future arrival rates. For a fixed action $u\in U$, an arrival with
mark $z$ sends $(x,\lambda)$ to
\begin{equation*}
 \Gamma(t,x,\lambda,u,z)
 =\bigl(x+\gamma(t,x,u,z),\lambda+\beta\bigr).
\end{equation*}
For a general predictable control, the augmented state alone is not
asserted to be a Markov process.

\begin{remark}[Use of compensation]
The jump integral in~\eqref{eq:state-equation} is defined
as a finite pathwise sum. Without integrability of $\rho$, its
compensator integral need not be finite, so a global compensated
form of the state equation is not assumed. In the next section,
compensated integrals will be used after truncating the mark
envelope and stopping the intensity and, when necessary, the
state. The intensity itself can be compensated without
mark moment assumptions:
\[
 \dd\Lambda_t
 =\bigl[\alpha\lambda_\infty+(\beta-\alpha)\Lambda_{t-}\bigr]\dd t
 +\beta\int_E\widetilde N(\dd t,\dd z),
 \quad
 \widetilde N(\dd t,\dd z)=N(\dd t,\dd z)-\Lambda_{t-}m(\dd z)\,\dd t.
\]
\end{remark}

\subsection{The optimal control problem}
\label{subsec:optimal-control-problem}

Let $f$ and $h$ denote the running and terminal costs, respectively.

\begin{assumption}
\label{ass:costs}
$f\in C_b([0,T]\times\mathbb R^n\times\mathbb R^+\times U)$ and
$h\in C_b(\mathbb R^n\times\mathbb R^+)$.
\end{assumption}

For
$u\in\mathcal U_s$, consider the cost functional
\begin{equation}
 J(s,x,\lambda;u)
 =\mathbb E\bigg[
 \int_s^T f\bigl(t,X_t^{s,x,\lambda;u},
                     \Lambda_t^{s,\lambda},u_t\bigr)\,\dd t
 +h\bigl(X_T^{s,x,\lambda;u},\Lambda_T^{s,\lambda}\bigr)
 \bigg],
 \label{eq:cost-functional}
\end{equation}
and minimize the expected cost:
\begin{equation}
 V(s,x,\lambda)=\inf_{u\in\mathcal U_s}J(s,x,\lambda;u).
 \label{eq:value-function}
\end{equation}
In the running integral,
replacing $X_t,\Lambda_t$ by their left limits does not change the
cost, since each path has finitely many jumps.

Boundedness of the costs ensures that the objective is well defined
even when the state process has no finite moments. In particular,
\begin{equation}
 |J(s,x,\lambda;u)|\leq (T-s)\|f\|_\infty+\|h\|_\infty,
 \quad
 |V(s,x,\lambda)|\leq (T-s)\|f\|_\infty+\|h\|_\infty,
 \label{eq:cost-bound}
\end{equation}
and
\begin{equation}
 V(T,x,\lambda)=h(x,\lambda).
 \label{eq:terminal-value}
\end{equation}
Throughout, we use the deterministic cost bound
\begin{equation}
 B:=T\|f\|_\infty+\|h\|_\infty.
 \label{eq:common-cost-bound}
\end{equation}

\section{Truncation and Continuity of the Value Function}
\label{sec:approximation-continuity}

In this section, we establish the continuity of the value
function without imposing moment conditions on the mark
envelope. To this end, we truncate the jump coefficient
while keeping the Hawkes intensity and arrival times unchanged.

\subsection{Mark truncation and localization}
\label{subsec:mark-truncation}

For $M\geq1$, set
\begin{equation}
 E_M=\{z\in E:\rho(z)\leq M\},\quad
 \gamma^M(t,x,u,z)=\gamma(t,x,u,z)\mathbf1_{E_M}(z).
 \label{eq:mark-truncation}
\end{equation}
Then $E_M\uparrow E$ up to an $m$-null set and, from~\eqref{eq:jump-coefficient},
\begin{equation}
\begin{aligned}
 |\gamma^M(t,x,u,z)|&\leq M(1+|x|),\\
 |\gamma^M(t,x,u,z)-\gamma^M(t,x',u,z)|&\leq M|x-x'|.
\end{aligned}
\label{eq:truncated-jump-bounds}
\end{equation}
Keep the noises and the control in~\eqref{eq:state-equation}
fixed, and define
\begin{equation}
 \dd X_t^M=g(t,X_{t-}^M,u_t)\,\dd t
   +\sigma(t,X_{t-}^M,u_t)\,\dd W_t
   +\int_E\gamma^M(t,X_{t-}^M,u_t,z)\,N(\dd t,\dd z),
 \quad X_s^M=x.
\label{eq:truncated-state}
\end{equation}
We denote the solution of~\eqref{eq:truncated-state} by
$X^{M,s,x,\lambda;u}$. For fixed initial data, we write $X^{M,u}$
or simply $X^M$ if the control is clear.
Proposition~\ref{prop:state-wellposedness} applies to this equation.
The processes $N$ and $\Lambda$ are exactly those in
\eqref{eq:hawkes-model}: a mark outside $E_M$ still increases the
intensity by $\beta$. Thus $M$ bounds the envelope of the retained
jump coefficient, not the actual jump size, which can still grow
with $|X_{t-}^M|$.

Define
\begin{equation}
 J^M(s,x,\lambda;u)
 =\mathbb E\left[\int_s^T f(t,X_t^M,\Lambda_t,u_t)\,\dd t
                       +h(X_T^M,\Lambda_T)\right],\quad
 V^M(s,x,\lambda)=\inf_{u\in\mathcal U_s}J^M(s,x,\lambda;u).
\label{eq:truncated-cost}
\end{equation}

\begin{proposition}
\label{prop:uniform-cost-approximation}
Suppose Assumptions~\ref{ass:state-coefficients} and~\ref{ass:costs} hold.
Let $M\geq1$. For every $(s,x,\lambda)\in[0,T]\times \mathbb R^n\times\mathbb R^+$,
\begin{equation}
\begin{aligned}
 \sup_{u\in\mathcal U_s}|J^M(s,x,\lambda;u)-J(s,x,\lambda;u)|
 &\leq 2BC(1+\lambda)m(E\setminus E_M),\\
 |V^M(s,x,\lambda)-V(s,x,\lambda)|
 &\leq 2BC(1+\lambda)m(E\setminus E_M).
\end{aligned}
\label{eq:uniform-cost-approximation}
\end{equation}
In particular, $V^M\to V$ locally uniformly on $[0,T]\times \mathbb R^n\times\mathbb R^+$.
\end{proposition}

\begin{proof}
Let
\[
 \tau_M^{\mathrm{om}}=\inf\{t\in(s,T]:N((s,t]\times(E\setminus E_M))\geq1\},
 \qquad A_M=\{\tau_M^{\mathrm{om}}\leq T\}.
\]
As in Proposition~\ref{prop:state-wellposedness}, set $S_0=s$.
Suppose $X^M$ and $X$ agree at $S_j$ on
$\{S_j<\tau_M^{\mathrm{om}}\}\in\mathcal F_{S_j}^s$.
By~\eqref{eq:state-equation} and~\eqref{eq:truncated-state}, diffusion
uniqueness gives equality on $[S_j,S_{j+1})\cap[s,T]$ on this event.
If $S_{j+1}<\tau_M^{\mathrm{om}}$, then $S_{j+1}\leq T$,
$Z_{j+1}\in E_M$ and
\[
\begin{aligned}
 X_{S_{j+1}}^M
 &=X_{S_{j+1}-}^M+
    \gamma^M(S_{j+1},X_{S_{j+1}-}^M,u_{S_{j+1}},Z_{j+1})\\
 &=X_{S_{j+1}-}+
    \gamma(S_{j+1},X_{S_{j+1}-},u_{S_{j+1}},Z_{j+1})\\
 &=X_{S_{j+1}}.
\end{aligned}
\]
Induction over the finitely many arrivals gives $X_t^M=X_t$
for $s\leq t<\tau_M^{\mathrm{om}}$, $t\leq T$, and hence
\begin{equation}
\label{eq:agreement-on-retained-marks}
 X_t^M=X_t,\qquad s\leq t\leq T,\quad
 \text{on }A_M^c=\{\tau_M^{\mathrm{om}}>T\}.
\end{equation}
The intensity is unchanged throughout.
With the cost bound~\eqref{eq:common-cost-bound}, it holds that
\[
\left|\int_s^T
 [f(t,X_t^M,\Lambda_t,u_t)-f(t,X_t,\Lambda_t,u_t)]\,\dd t
       +h(X_T^M,\Lambda_T)-h(X_T,\Lambda_T)\right|
\leq2B\mathbf1_{A_M}.
\]
From~\eqref{eq:hawkes-compensation-formula} and~\eqref{eq:intensity-moments},
\begin{equation}
 \mathbb P(A_M)
 \leq\mathbb E N((s,T]\times(E\setminus E_M))
 =m(E\setminus E_M)\int_s^T\mathbb E\Lambda_r\,\dd r
 \leq C(1+\lambda)m(E\setminus E_M).
\label{eq:omitted-mark-probability}
\end{equation}
Combining the pathwise cost bound with~\eqref{eq:omitted-mark-probability} yields the first estimate. The second follows from $|\inf_u a_u-\inf_u b_u|\leq\sup_u|a_u-b_u|$. Finally,
$m(E\setminus E_M)\downarrow0$, and $\lambda$ is bounded on each
compact starting set.
\end{proof}

For a Poisson-driven equation, truncating the jumps is enough to obtain the moment estimates
in Goldys and Wu~\cite[Section~3]{GoldysWu2016}. In the Hawkes
case, this need not be true even if the marks are bounded. The
following example explains why a further localization is needed.

\begin{example}[Moment divergence with bounded marks]
\label{ex:bounded-mark-moment-divergence}
Take a singleton mark space, a singleton control set, $\beta>0$,
$\lambda=\beta$ and $x>0$. Consider
$\dd X_t=cX_{t-}\,\dd N_t,\; X_s=x,\; c>0.$
The envelope is bounded by $c$, and
\[
 X_t=x(1+c)^{N_t},\quad
 \mathbb E|X_T|^p=x^p\mathbb E(1+c)^{pN_T}.
\]
Put $H=T-s>0$ and $b=\beta e^{-\alpha H}$. By
\eqref{eq:intensity-explicit}, for $s<r\leq T$,
$\Lambda_{r-} \geq e^{-\alpha H}(\beta+\beta N_{r-}) =b(1+N_{r-}).$
On the same Poisson space, construct a pure birth process $Y$
starting from $Y_s=1$ by
\[
 Y_t=1+\int_{(s,t]\times E\times\mathbb R^+}
                  \mathbf1_{\{\theta\leq bY_{r-}\}}\Pi(\dd r,\dd z,\dd\theta).
\]
Its birth rate in state $k$ is $bk$. By induction over its
births and the Hawkes arrivals, $Y_t\leq1+N_t$ on $[s,T]$:
at equality every birth of $Y$ is also accepted by the Hawkes
process. The linear pure birth process is nonexplosive, since
$\sum_{k\geq1}(bk)^{-1}=\infty$. Its
probabilities $p_k(h)=\mathbb P(Y_{s+h}=k)$ satisfy
\[
 p_1'(h)=-bp_1(h),\quad
 p_k'(h)=b(k-1)p_{k-1}(h)-bkp_k(h),\quad k\geq2.
\]
The solution of these equations is
$p_k(h)=e^{-bh}(1-e^{-bh})^{k-1},\; k\geq1.$
Indeed, these probabilities satisfy the equations and sum to one.
Hence
\[
 \mathbb E|X_T|^p
 \geq x^p\mathbb E(1+c)^{p(Y_T-1)}
 =x^pe^{-bH}\sum_{k=0}^\infty
          \big[(1+c)^p(1-e^{-bH})\big]^k
 =\infty
\]
whenever $(1+c)^p(1-e^{-bH})\geq1$.
For any $H>0$ and $p>0$ this condition holds for sufficiently
large $c$. In contrast, with a Poisson count of constant rate
$\ell>0$,
\[
 \mathbb E|X_T|^p
 =x^p\exp\{\ell H[(1+c)^p-1]\}<\infty.
\]
Thus, in the Hawkes case, truncating the mark envelope alone
does not give global moment estimates of arbitrary order.
\end{example}

In view of Example~\ref{ex:bounded-mark-moment-divergence},
we further localize the intensity. For $R>\max\{\lambda,\lambda_\infty\}$, set
\begin{equation}
 \tau_R=\inf\{t\in[s,T]:\Lambda_t\geq R\}\wedge T,
 \quad \inf\varnothing=\infty.
 \label{eq:intensity-stop}
\end{equation}
In the stopped integrals the predictable intensity is bounded by
$R$, including at the exit jump.

\begin{lemma}
\label{lem:truncated-moments}
Suppose Assumption~\ref{ass:state-coefficients} holds.
Fix $M\geq1$, $p\geq2$, $(s,x,\lambda)\in[0,T]\times\mathbb R^n
\times\mathbb R^+$, $u\in\mathcal U_s$ and $R>\max\{\lambda,\lambda_\infty\}$.
Let $X^M$ and $\tau_R$ be as in~\eqref{eq:truncated-state}
and~\eqref{eq:intensity-stop}. Then, for $s\leq t\leq T$,
\begin{equation}
 \mathbb E\sup_{s\leq r\leq t}|X_{r\wedge\tau_R}^M|^p
 \leq C_{M,R}(1+|x|^p).
 \label{eq:truncated-moments}
\end{equation}
For $s\leq b\leq b+\delta\leq T$,
\begin{equation}
 \mathbb E\sup_{b\leq r\leq b+\delta}
 |X_{r\wedge\tau_R}^M-X_{b\wedge\tau_R}^M|^p
 \leq C_{M,R}(1+|x|^p)(\delta^{p/2}+\delta).
 \label{eq:truncated-increments}
\end{equation}
The bounds are uniform in $s$ and $u$.
\end{lemma}

\begin{proof}
First take a stopping time $\tau$ with $\tau\leq\tau_R$.
Fix deterministic $s\leq a<b\leq T$ and a predictable integrand
$G_r(z)$ satisfying
$\mathbb E\int_a^b\mathbf1_{\{r\leq\tau\}}
\int_E |G_r(z)|^pm(\dd z)\,\dd r<\infty$.
For $a\leq q\leq b$, we write the stopped jump integral as
\begingroup
\small
\begin{equation}
\label{eq:stopped-jump-decomposition}
 \int_{(a,q]\times E}\mathbf1_{\{r\leq\tau\}}G_r(z)N(\dd r,\dd z)
 =\int_{(a,q]\times E}\mathbf1_{\{r\leq\tau\}}G_r(z)
                  \widetilde N(\dd r,\dd z)
 +\int_a^q\mathbf1_{\{r\leq\tau\}}\Lambda_{r-}
                         \int_E G_r(z)m(\dd z)\,\dd r .
\end{equation}
\endgroup
According to~\eqref{eq:hawkes-model} and~\eqref{eq:hawkes-compensator},
the compensated integral equals the integral of
$\mathbf1_{\{r\leq\tau\}}G_r(z)\mathbf1_{\{\theta\leq\Lambda_{r-}\}}$
against $\Pi(\dd r,\dd z,\dd\theta)-\dd r\,m(\dd z)\,\dd\theta$.
Combining~\eqref{eq:stopped-jump-decomposition} with the maximal
inequality for compensated Poisson integrals
\cite[Chapter~4]{Applebaum2009}, \cite{Dirksen2014}, and
H\"older's inequality, we obtain
\begin{align}
 &\mathbb E\sup_{a\leq q\leq b}
 \left|\int_{(a,q]\times E}\mathbf1_{\{r\leq\tau\}}G_r(z)N(\dd r,\dd z)\right|^p\notag\\
 &\leq C\mathbb E\left|
 \int_a^b\mathbf1_{\{r\leq\tau\}}\Lambda_{r-}
 \int_E|G_r(z)|^2m(\dd z)\,\dd r\right|^{p/2}\notag\\
 &\quad+C\mathbb E\int_a^b\mathbf1_{\{r\leq\tau\}}\Lambda_{r-}
 \int_E|G_r(z)|^pm(\dd z)\,\dd r\notag\\
 &\quad+C\mathbb E\left(
 \int_a^b\mathbf1_{\{r\leq\tau\}}\Lambda_{r-}
 \int_E|G_r(z)|m(\dd z)\,\dd r\right)^p\notag\\
 &\leq C_R\left[(b-a)^{p/2-1}+1+(b-a)^{p-1}\right]\notag\\
 &\quad\times\int_a^b\mathbb E\left[
 \mathbf1_{\{r\leq\tau\}}\int_E|G_r(z)|^pm(\dd z)\right]\dd r,
 \label{eq:stopped-jump-maximal}
\end{align}
where $m(E)=1$ and $\mathbf1_{\{r\leq\tau\}}\Lambda_{r-}\leq R$.

For $k>|x|$, let
\[
 \tau_{R,k}^X=\tau_R\wedge\inf\{r\in[s,T]:|X_r^M|\geq k\}.
\]
We apply H\"older's inequality, the Burkholder--Davis--Gundy (BDG)
inequality and~\eqref{eq:stopped-jump-maximal} to the three integrals
in the stopped equation~\eqref{eq:truncated-state}, respectively.
In view of~\eqref{eq:continuous-coefficients}
and~\eqref{eq:truncated-jump-bounds}, we have
\begin{align}
 \mathbb E\sup_{s\leq q\leq t}|X_{q\wedge\tau_{R,k}^X}^M|^p
 &\leq C|x|^p+C\mathbb E\sup_{s\leq q\leq t}
 \left|\int_s^{q\wedge\tau_{R,k}^X}g(r,X_{r-}^M,u_r)\,\dd r\right|^p\notag\\
 &\quad+C\mathbb E\sup_{s\leq q\leq t}
 \left|\int_s^{q\wedge\tau_{R,k}^X}\sigma(r,X_{r-}^M,u_r)\,\dd W_r\right|^p\notag\\
 &\quad+C\mathbb E\sup_{s\leq q\leq t}
 \left|\int_{(s,q\wedge\tau_{R,k}^X]\times E}
           \gamma^M(r,X_{r-}^M,u_r,z)N(\dd r,\dd z)\right|^p\notag\\
 &\leq C|x|^p+C T^{p-1}\mathbb E\int_s^{t\wedge\tau_{R,k}^X}
                  |g(r,X_{r-}^M,u_r)|^p\,\dd r\notag\\
 &\quad+C\mathbb E\left(\int_s^{t\wedge\tau_{R,k}^X}
              \|\sigma(r,X_{r-}^M,u_r)\|_{\mathrm{HS}}^2\,\dd r\right)^{p/2}\notag\\
 &\quad+C_R\mathbb E\int_s^{t\wedge\tau_{R,k}^X}\int_E
              |\gamma^M(r,X_{r-}^M,u_r,z)|^pm(\dd z)\,\dd r\notag\\
 &\leq C|x|^p+C_{M,R}\int_s^t(1+\mathbb E\sup_{s\leq q\leq r}|X_{q\wedge\tau_{R,k}^X}^M|^p)\,\dd r\notag\\
 &\leq C_{M,R}(1+|x|^p),
 \label{eq:moment-gronwall}
\end{align}
where we use Gronwall's inequality in the final step.
The constant in~\eqref{eq:moment-gronwall} is independent of $k$.
Proposition~\ref{prop:state-wellposedness} ensures bounded
paths for the truncated equation as well. Hence
$\tau_{R,k}^X=\tau_R$ for all sufficiently large $k$ almost surely,
and Fatou's lemma in~\eqref{eq:moment-gronwall} proves~\eqref{eq:truncated-moments}.

The same drift and diffusion estimates apply on $[b,b+\delta]$.
Together with~\eqref{eq:stopped-jump-maximal} at $\tau=\tau_R$
and~\eqref{eq:truncated-moments}, they give
\[
\begin{aligned}
 &\mathbb E\sup_{b\leq q\leq b+\delta}
 |X_{q\wedge\tau_R}^M-X_{b\wedge\tau_R}^M|^p\\
 &\leq C_{M,R}
   \left[\delta^{p-1}+\delta^{p/2-1}+1\right]
   \int_b^{b+\delta}
   \left(1+\mathbb E\sup_{s\leq v\leq r}|X_{v\wedge\tau_R}^M|^p\right)\dd r\\
 &\leq C_{M,R}(1+|x|^p)
           (\delta^p+\delta^{p/2}+\delta)\\
 &\leq C_{M,R}(1+|x|^p)(\delta^{p/2}+\delta).
\end{aligned}
\]

\end{proof}

\subsection{Stability and continuity of the value function}
\label{subsec:spatial-stability}

For a fixed initial intensity, both state equations share the same arrival measure.

\begin{lemma}
\label{lem:localized-spatial-stability}
Suppose Assumption~\ref{ass:state-coefficients} holds.
Fix $M\geq1$, $s\in[0,T]$, $x,x'\in\mathbb R^n$,
$\lambda>0$ and $u\in\mathcal U_s$. Let $X^M=X^{M,s,x,\lambda;u}$
and $\overline X^M=X^{M,s,x',\lambda;u}$ be driven by the same $(W,\Pi)$.
For $p\geq2$, $R>\max\{\lambda,\lambda_\infty\}$ and
$\tau_R$ as in~\eqref{eq:intensity-stop},
\begin{equation}
\label{eq:localized-spatial-stability}
 \mathbb E\sup_{s\leq r\leq t}
 |X_{r\wedge\tau_R}^M-\overline X_{r\wedge\tau_R}^M|^p
 \leq C_{M,R}|x-x'|^p,\quad s\leq t\leq T .
\end{equation}
\end{lemma}

\begin{proof}
Subtract the two stopped equations in~\eqref{eq:truncated-state}:
\begin{equation}
\label{eq:spatial-stopped-difference}
\begin{aligned}
 X_{q\wedge\tau_R}^M-\overline X_{q\wedge\tau_R}^M
 &=x-x'+\int_s^q\mathbf1_{\{r\leq\tau_R\}}
     [g(r,X_{r-}^M,u_r)-g(r,\overline X_{r-}^M,u_r)]\,\dd r\\
 &\quad+\int_s^q\mathbf1_{\{r\leq\tau_R\}}
     [\sigma(r,X_{r-}^M,u_r)-\sigma(r,\overline X_{r-}^M,u_r)]\,\dd W_r\\
 &\quad+\int_{(s,q]\times E}\mathbf1_{\{r\leq\tau_R\}}
 [\gamma^M(r,X_{r-}^M,u_r,z)
     -\gamma^M(r,\overline X_{r-}^M,u_r,z)]N(\dd r,\dd z).
\end{aligned}
\end{equation}
By H\"older's inequality, the BDG inequality and~\eqref{eq:stopped-jump-maximal},
the coefficient bounds~\eqref{eq:continuous-coefficients}
and~\eqref{eq:truncated-jump-bounds} yield the following estimate
for~\eqref{eq:spatial-stopped-difference}:
\begin{align*}
 &\mathbb E\sup_{s\leq r\leq t}|X_{r\wedge\tau_R}^M-\overline X_{r\wedge\tau_R}^M|^p\\
 &\leq C|x-x'|^p
 +CT^{p-1}\mathbb E\int_s^{t\wedge\tau_R}
 |g(r,X_{r-}^M,u_r)-g(r,\overline X_{r-}^M,u_r)|^p\,\dd r\\
 &\quad+C\mathbb E\left(\int_s^{t\wedge\tau_R}
 \|\sigma(r,X_{r-}^M,u_r)-\sigma(r,\overline X_{r-}^M,u_r)\|_{\mathrm{HS}}^2
 \,\dd r\right)^{p/2}\\
 &\quad+C_R\mathbb E\int_s^{t\wedge\tau_R}\int_E
 |\gamma^M(r,X_{r-}^M,u_r,z)
 -\gamma^M(r,\overline X_{r-}^M,u_r,z)|^p m(\dd z)\,\dd r\\
 &\leq C|x-x'|^p+C_{M,R}\int_s^t \mathbb E\sup_{s\leq q\leq r}|X_{q\wedge\tau_R}^M-\overline X_{q\wedge\tau_R}^M|^p\,\dd r\\
 &\leq C_{M,R}|x-x'|^p,
\end{align*}
where the last inequality follows from Gronwall's lemma.
\end{proof}

So far the two systems have had common arrivals. If the initial
intensities differ, however, this need not be the case. Rather
than estimate the size of a noncommon jump, we bound the
probability that such a jump occurs.

\begin{proposition}
\label{prop:spatial-probability-continuity}
Suppose Assumption~\ref{ass:state-coefficients} holds.
Fix $M\geq1$, $s\in[0,T]$, $x,x'\in\mathbb R^n$,
$\lambda,\mu>0$ and $u\in\mathcal U_s$. Let
\[
 (X^M,\Lambda)=(X^{M,s,x,\lambda;u},\Lambda^{s,\lambda}),\qquad
 (\widehat X^M,\widehat\Lambda)=(X^{M,s,x',\mu;u},\Lambda^{s,\mu})
\]
be driven by the same $(W,\Pi)$.
For $p\geq2$, $R>\max\{\lambda,\mu,\lambda_\infty\}$ and $\varepsilon>0$,
\begin{equation}
\label{eq:spatial-probability-bound}
\begin{aligned}
 &\mathbb P\left(\sup_{s\leq r\leq T}|X_r^M-\widehat X_r^M|
                  >\varepsilon\right)\\
 &\leq C_{M,R}\varepsilon^{-p}|x-x'|^p
       +\frac{C(1+\lambda^p)}{R^p}
       +1-\exp\left\{-\frac{|\lambda-\mu|}{\alpha}
                            (1-e^{-\alpha(T-s)})\right\}.
\end{aligned}
\end{equation}
In particular, for every compact $\mathcal K\subset \mathbb R^n\times\mathbb R^+$,
\begin{equation}
\label{eq:spatial-probability-continuity}
\begin{aligned}
 &\lim_{\delta\downarrow0}\sup_{s\in[0,T]}
 \sup_{u\in\mathcal U_s}
 \sup_{\substack{(x,\lambda),(x',\mu)\in\mathcal K\\
                 |x-x'|+|\lambda-\mu|\leq\delta}}
 \mathbb P\left(\sup_{s\leq r\leq T}
  (|X_r^M-\widehat X_r^M|+|\Lambda_r-\widehat\Lambda_r|)
                       >\varepsilon\right)=0 .
\end{aligned}
\end{equation}
\end{proposition}

\begin{proof}
Introduce $\overline X^M$ starting from $x'$ but using the
arrival measure $N^{s,\lambda}$ of the first system and the same
$W$ and $u$. Let $\zeta$ be the first unmatched arrival of
$N^{s,\lambda}$ and $N^{s,\mu}$, as in
Lemma~\ref{lem:first-unmatched-arrival}. Denote by $S_j^{\mathrm{union}}$
the $j$th arrival time in the union of the two processes on $(s,T]$,
counting common arrivals once and setting $S_j^{\mathrm{union}}=\infty$
if there is no such arrival.
Set $S_0^{\mathrm{union}}=s$. Both $\overline X^M$ and $\widehat X^M$
start from $x'$. Suppose they agree at $S_j^{\mathrm{union}}$ on
$\{S_j^{\mathrm{union}}<\zeta\}\in\mathcal F_{S_j^{\mathrm{union}}}^s$.
On this event, diffusion uniqueness gives equality on
$[S_j^{\mathrm{union}},S_{j+1}^{\mathrm{union}})\cap[s,T]$ and hence equality
of the left limits at $S_{j+1}^{\mathrm{union}}$ if $S_{j+1}^{\mathrm{union}}\leq T$.
On $\{S_{j+1}^{\mathrm{union}}<\zeta\}$, the arrival is common
with the same mark $z$. Hence
\[
\begin{aligned}
 \overline X_{S_{j+1}^{\mathrm{union}}}^M
 &=\overline X_{S_{j+1}^{\mathrm{union}}-}^M+
   \gamma^M(S_{j+1}^{\mathrm{union}},\overline X_{S_{j+1}^{\mathrm{union}}-}^M,
                         u_{S_{j+1}^{\mathrm{union}}},z)\\
 &=\widehat X_{S_{j+1}^{\mathrm{union}}-}^M+
   \gamma^M(S_{j+1}^{\mathrm{union}},\widehat X_{S_{j+1}^{\mathrm{union}}-}^M,
                         u_{S_{j+1}^{\mathrm{union}}},z)\\
 &=\widehat X_{S_{j+1}^{\mathrm{union}}}^M .
\end{aligned}
\]
Both arrival processes have finitely many points on $[s,T]$.
Induction over the successive arrivals shows that the paths agree before $\zeta$. In particular,
$\overline X_r^M=\widehat X_r^M$ for $s\leq r\leq T$ on $\{\zeta>T\}$.
Consequently,
\[
\begin{aligned}
 &\mathbb P\left(\sup_{s\leq r\leq T}
                       |X_r^M-\widehat X_r^M|>\varepsilon\right)\\
 &\leq\mathbb P(\zeta\leq T)
     +\mathbb P\left(\sup_{s\leq r\leq T}
                         |X_r^M-\overline X_r^M|>\varepsilon\right)\\
 &\leq\mathbb P(\zeta\leq T)
     +\mathbb P\left(\sup_{s\leq r\leq T}\Lambda_r\geq R\right)
     +\varepsilon^{-p}\mathbb E\sup_{s\leq r\leq T}
             |X_{r\wedge\tau_R}^M-\overline X_{r\wedge\tau_R}^M|^p.
\end{aligned}
\]
With the help of~\eqref{eq:first-unmatched-survival},
\eqref{eq:intensity-moments} and~\eqref{eq:localized-spatial-stability} in Lemma~\ref{lem:localized-spatial-stability},
we arrive at~\eqref{eq:spatial-probability-bound}.

From~\eqref{eq:intensity-before-unmatched}, on $\{\zeta>T\}$,
the intensity difference is at most $|\lambda-\mu|$ for all $r\in[s,T]$. Thus for
$|\lambda-\mu|\leq\varepsilon/2$,
\begin{align*}
 &\mathbb P\left(\sup_{s\leq r\leq T}
 (|X_r^M-\widehat X_r^M|+|\Lambda_r-\widehat\Lambda_r|)
                  >\varepsilon\right)\\
 &\leq\mathbb P(\zeta\leq T)
     +\mathbb P\left(\sup_{s\leq r\leq T}\Lambda_r\geq R\right)
     + (2/\varepsilon)^p\mathbb E\sup_{s\leq r\leq T}
              |X_{r\wedge\tau_R}^M-\overline X_{r\wedge\tau_R}^M|^p\\
 &\leq C|\lambda-\mu|+
       C(1+\lambda^p)R^{-p}+
       C_{M,R}\varepsilon^{-p}|x-x'|^p.
\end{align*}
For starting points in $\mathcal K$, take $R$ above their intensity
range. We obtain~\eqref{eq:spatial-probability-continuity}
by letting $\delta\downarrow0$ first and then $R\uparrow\infty$.
\end{proof}

For two truncated systems starting in a compact set
$\mathcal K\subset\mathbb R^n\times\mathbb R^+$, fix $K>0$ and
$R>\max\{\lambda_\infty,\sup_{(x,\lambda)\in\mathcal K}\lambda\}$. Set
\[
 \tau_R^{\mathrm{com}}=\inf\{r\in[s,T]:\Lambda_r\vee\widehat\Lambda_r\geq R\}\wedge T.
\]
By virtue of~\eqref{eq:intensity-moments} and~\eqref{eq:truncated-moments}, we have
\begin{equation}
\label{eq:localization-tails}
\begin{aligned}
 \mathbb P\left(\sup_{s\leq r\leq T}
                     (\Lambda_r\vee\widehat\Lambda_r)\geq R\right)
 &\leq C_{\mathcal K}R^{-2},\\
 \mathbb P\left(\sup_{s\leq r\leq\tau_R^{\mathrm{com}}}
                 (|X_r^M|\vee|\widehat X_r^M|)\geq K\right)
 &\leq C_{M,R,\mathcal K}K^{-2}.
\end{aligned}
\end{equation}
Indeed, the second probability is bounded by
\[
 K^{-2}\mathbb E\sup_{s\leq r\leq T}
       |X_{r\wedge\tau_R^{\mathrm{com}}}^M|^2+
 K^{-2}\mathbb E\sup_{s\leq r\leq T}
       |\widehat X_{r\wedge\tau_R^{\mathrm{com}}}^M|^2,
\]
and Lemma~\ref{lem:truncated-moments} applies to either system
stopped at $\tau_R^{\mathrm{com}}$.

Controls with different starting times are predictable with respect
to different increment filtrations. To compare the corresponding
states, we work on a common elapsed-time space. On a canonical product probability space
$(\Omega^0,\mathcal F^0,\mathbb P^0)$, let $(W^0,\Pi^0)$ have
the same Brownian--Poisson law as $(W,\Pi)$ in
Section~\ref{sec:formulation}. Write $\mathbb E^0$ for
expectation under $\mathbb P^0$ and
$\mathbb F^{\mathrm{el},\mathrm{raw}}=
(\mathcal F_r^{\mathrm{el},\mathrm{raw}})_{r\geq0}$
for the raw natural filtration of $(W^0,\Pi^0)$.
Let $\mathcal V$ be the class of predictable $U$-valued
processes $v=(v_r)_{0\leq r\leq T}$ for the usual augmentation
of this filtration, identified up to
$\dd r\otimes\mathbb P^0$-almost everywhere equality. For a problem starting at $s$,
only $v|_{[0,T-s]}$ is used.

Write $\Theta_s$ for the map from the original noise path to
the elapsed-time path, defined by
\[
 W_r^0(\Theta_s\omega)=W_{s+r}(\omega)-W_s(\omega),\quad
 \Pi^0((0,r]\times A)(\Theta_s\omega)
                  =\Pi((s,s+r]\times A)(\omega)
\]
for $r\geq0$ and measurable $A\subset E\times\mathbb R^+$ of
finite intensity. Independent stationary increments give
$\mathbb P\circ\Theta_s^{-1}=\mathbb P^0$.
The map takes the raw elapsed-time filtration at $r$ back to
the raw increment filtration at $s+r$.

For $v\in\mathcal V$, choose a raw predictable representative
and set
$u_{s+r}(\omega)=v_r(\Theta_s\omega), \; 0<r\leq T-s.$
Then $u\in\mathcal U_s$. Conversely, each $u\in\mathcal U_s$
has such a representation, modulo $\dd t\otimes\mathbb P$-null
sets. Indeed, predictable rectangles for the increment
filtration are pullbacks of predictable rectangles for the
elapsed-time filtration, and the representation extends to
predictable $U$-valued processes by measurability. The usual
augmentations do not change the representatives modulo the
product measure. The elapsed-time policy can be extended
after $T-s$ by a fixed action in $U$.

For a square-integrable predictable Brownian integrand $H$ on the elapsed-time space,
\[
 \left(\int_0^r H_q\,\dd W^0_q\right)(\Theta_s\omega)
 =\int_s^{s+r}H_{a-s}(\Theta_s\omega)\,\dd W_a .
\]
This follows first for elementary integrands and then by the
isometry and Doob's inequality, since
$\mathbb P\circ\Theta_s^{-1}=\mathbb P^0$. The equality holds
simultaneously in $r$ up to indistinguishability.
Localization extends this identity to locally square-integrable
integrands. Time integrals and finite jump sums are preserved
by the same pullback. Consequently the elapsed-time solution,
pulled back through $\Theta_s$, satisfies the original equation
under $u$. Pathwise uniqueness identifies the two solutions.
The corresponding costs agree, both before and after truncation.

On the elapsed-time space, let
\begin{equation}
\left\{
\begin{aligned}
 \dd X_r^{0,s,x,\lambda;v,M}
&=g(s+r,X_{r-}^{0,s,x,\lambda;v,M},v_r)\,\dd r
+\sigma(s+r,X_{r-}^{0,s,x,\lambda;v,M},v_r)\,\dd W^0_r\\
 &\quad+\int_E\gamma^M(s+r,X_{r-}^{0,s,x,\lambda;v,M},v_r,z)
                                      N^{0,\lambda}(\dd r,\dd z),\quad
 X_0^{0,s,x,\lambda;v,M}=x,\\
 \dd\Lambda_r^{0,\lambda}
 &=\alpha(\lambda_\infty-\Lambda_{r-}^{0,\lambda})\,\dd r
                        +\beta\,\dd N_r^{0,\lambda},
 \quad \Lambda_0^{0,\lambda}=\lambda,
\end{aligned}
\right.
\label{eq:elapsed-state}
\end{equation}
Here $N^{0,\lambda}(\dd r,\dd z)
 =\int_0^\infty\mathbf1_{\{\theta\leq \Lambda_{r-}^{0,\lambda}\}}
                               \Pi^0(\dd r,\dd z,\dd\theta),$ $N_r^{0,\lambda}=N^{0,\lambda}((0,r]\times E)$ and
$\widetilde N^{0,\lambda}(\dd r,\dd z) =N^{0,\lambda}(\dd r,\dd z)-\Lambda_{r-}^{0,\lambda} m(\dd z)\,\dd r.$
 Write
$X^{0,s,x,\lambda;v}$ for the untruncated state process, and define
\begin{equation}
 \mathcal J^M(s,x,\lambda;v)
 =\mathbb E^0\bigg[
 \int_0^{T-s} f(s+r,X_r^{0,s,x,\lambda;v,M},\Lambda_r^{0,\lambda},v_r)\,\dd r
 +h(X_{T-s}^{0,s,x,\lambda;v,M},\Lambda_{T-s}^{0,\lambda})\bigg].
\label{eq:elapsed-cost}
\end{equation}
Define $\mathcal J$ by omitting $M$.
For $u_{s+r}=v_r\circ\Theta_s$, the identification above and~\eqref{eq:elapsed-cost} yield
\begin{equation}
\label{eq:elapsed-cost-identification}
 J^M(s,x,\lambda;u)=\mathcal J^M(s,x,\lambda;v),~~
 J(s,x,\lambda;u)=\mathcal J(s,x,\lambda;v).
\end{equation}
Both transfers of controls are available, so
\begin{equation}
 V^M(s,x,\lambda)=\inf_{v\in\mathcal V}\mathcal J^M(s,x,\lambda;v),
 \quad
 V(s,x,\lambda)=\inf_{v\in\mathcal V}\mathcal J(s,x,\lambda;v).
 \label{eq:elapsed-value}
\end{equation}

\begin{lemma}
\label{lem:localized-temporal-comparison}
Suppose Assumption~\ref{ass:state-coefficients} holds.
Fix $M\geq1$, $R>\lambda_\infty$ and $K>0$.
For $s,t\in[0,T]$, $v\in\mathcal V$, $x\in\mathbb R^n$ with $|x|<K$
and $0<\lambda<R$, write $X^{0,a,M}=X^{0,a,x,\lambda;v,M}$,
$a\in\{s,t\}$, for the solutions of~\eqref{eq:elapsed-state} driven
by the same $(W^0,\Pi^0)$. Set
\[
 \tau=\inf\bigl\{r\in[0,T-(s\vee t)]:
 \Lambda_r^{0,\lambda}\geq R\ \text{or}\
 |X_r^{0,s,M}|\vee |X_r^{0,t,M}|\geq K\bigr\}
 \wedge [T-(s\vee t)].
\]
There exists $\eta_{M,K}:[0,T]\to[0,\infty)$ with
$\eta_{M,K}(\delta)\to0$ as $\delta\downarrow0$ such that, uniformly
in $s,t,v,x,\lambda$ as above,
\begin{equation}
 \mathbb E^0\sup_{0\leq r\leq T-(s\vee t)}
 |X_{r\wedge\tau}^{0,s,M}-X_{r\wedge\tau}^{0,t,M}|^2
 \leq C_{M,R}\eta_{M,K}(|s-t|).
 \label{eq:localized-temporal-comparison}
\end{equation}
\end{lemma}

\begin{proof}
Define temporal moduli, with $q,q'\in[0,T]$, by
\begin{align*}
 \omega_{g,K}(\delta)
 &=\sup_{\substack{|q-q'|\leq\delta,\ |x|\leq K\\u\in U}}
                           |g(q,x,u)-g(q',x,u)|,\\
 \omega_{\sigma,K}(\delta)
 &=\sup_{\substack{|q-q'|\leq\delta,\ |x|\leq K\\u\in U}}
                   \|\sigma(q,x,u)-\sigma(q',x,u)\|_{\mathrm{HS}},\\
 \omega_{\gamma,M,K}(\delta,z)
 &=\mathbf1_{E_M}(z)
   \sup_{\substack{|q-q'|\leq\delta,\ |x|\leq K\\u\in U}}
                         |\gamma(q,x,u,z)-\gamma(q',x,u,z)|.
\end{align*}
The supremum defining $\omega_{\gamma,M,K}$ can be taken
over a countable dense subset of the compact constraint set,
so $\omega_{\gamma,M,K}(\delta,\cdot)$ is Borel measurable.
Compactness and continuity imply
\[
 \omega_{g,K}(\delta)+\omega_{\sigma,K}(\delta)\longrightarrow0,
 \quad
 \omega_{\gamma,M,K}(\delta,z)\longrightarrow0
 \quad\text{for }m\text{-almost every }z.
\]
Also $0\leq\omega_{\gamma,M,K}(\delta,z)\leq2M(1+K)$.
It follows from dominated convergence that
\begin{equation}
 \eta_{M,K}(\delta)
 :=\omega_{g,K}(\delta)^2+\omega_{\sigma,K}(\delta)^2
       +\int_E\omega_{\gamma,M,K}(\delta,z)^2m(\dd z)
 \longrightarrow0.
 \label{eq:temporal-modulus}
\end{equation}
From~\eqref{eq:continuous-coefficients},~\eqref{eq:truncated-jump-bounds}
and the definitions of the temporal moduli, for $r\leq\tau$, we have
\[
\begin{aligned}
 |g(s+r,X_{r-}^{0,s,M},v_r)-g(t+r,X_{r-}^{0,t,M},v_r)|
 &\leq L|X_{r-}^{0,s,M}-X_{r-}^{0,t,M}|
                       +\omega_{g,K}(|s-t|),\\
 \|\sigma(s+r,X_{r-}^{0,s,M},v_r)-\sigma(t+r,X_{r-}^{0,t,M},v_r)\|_{\mathrm{HS}}
 &\leq L|X_{r-}^{0,s,M}-X_{r-}^{0,t,M}|
                       +\omega_{\sigma,K}(|s-t|),\\
 |\gamma^M(s+r,X_{r-}^{0,s,M},v_r,z)
             -\gamma^M(t+r,X_{r-}^{0,t,M},v_r,z)|
 &\leq M|X_{r-}^{0,s,M}-X_{r-}^{0,t,M}|
                       +\omega_{\gamma,M,K}(|s-t|,z).
\end{aligned}
\]
The two equations in~\eqref{eq:elapsed-state} use the same
arrival measure, so no unmatched-arrival term occurs.
From H\"older's inequality, the BDG inequality and
\eqref{eq:stopped-jump-maximal} at $p=2$, it follows that
\begin{align*}
 &\mathbb E^0\sup_{0\leq w\leq q}
 \left|\int_0^{w\wedge\tau}
 [g(s+r,X_{r-}^{0,s,M},v_r)-g(t+r,X_{r-}^{0,t,M},v_r)]\,\dd r\right|^2\\
 &\quad\leq 2T L^2\int_0^q \mathbb E^0\sup_{0\leq w\leq r}|X_{w\wedge\tau}^{0,s,M}-X_{w\wedge\tau}^{0,t,M}|^2\,\dd r\\ &\quad\quad+2T^2\omega_{g,K}(|s-t|)^2,\\
 &\mathbb E^0\sup_{0\leq w\leq q}
 \left|\int_0^{w\wedge\tau}
 [\sigma(s+r,X_{r-}^{0,s,M},v_r)
     -\sigma(t+r,X_{r-}^{0,t,M},v_r)]\,\dd W^0_r\right|^2\\
 &\quad\leq 8L^2\int_0^q \mathbb E^0\sup_{0\leq w\leq r}|X_{w\wedge\tau}^{0,s,M}-X_{w\wedge\tau}^{0,t,M}|^2\,\dd r\\ &\quad\quad+8T\omega_{\sigma,K}(|s-t|)^2,\\
 &\mathbb E^0\sup_{0\leq w\leq q}
 \left|\int_{(0,w\wedge\tau]\times E}
 [\gamma^M(s+r,X_{r-}^{0,s,M},v_r,z)
   -\gamma^M(t+r,X_{r-}^{0,t,M},v_r,z)]N^{0,\lambda}(\dd r,\dd z)\right|^2\\
 &\quad\leq C_RM^2\int_0^q \mathbb E^0\sup_{0\leq w\leq r}|X_{w\wedge\tau}^{0,s,M}-X_{w\wedge\tau}^{0,t,M}|^2\,\dd r\\
 &\quad\quad+C_R\int_E\omega_{\gamma,M,K}(|s-t|,z)^2m(\dd z).
\end{align*}
With the common initial state,~\eqref{eq:temporal-modulus} and Gronwall's inequality, we arrive at
 \begin{align*}
 \mathbb E^0\sup_{0\leq r\leq q}|X_{r\wedge\tau}^{0,s,M}-X_{r\wedge\tau}^{0,t,M}|^2
 &\leq C_{M,R}\eta_{M,K}(|s-t|)
 +C_{M,R}\int_0^q \mathbb E^0\sup_{0\leq w\leq r}|X_{w\wedge\tau}^{0,s,M}-X_{w\wedge\tau}^{0,t,M}|^2\,\dd r\\
 &\leq C_{M,R}\eta_{M,K}(|s-t|).
 \end{align*}
\end{proof}

\begin{lemma}
\label{lem:temporal-probability-continuity}
Suppose Assumption~\ref{ass:state-coefficients} holds.
Fix $M\geq1$ and a compact set $\mathcal K\subset\mathbb R^n\times\mathbb R^+$. For every $\varepsilon>0$,
\begin{equation}
\begin{aligned}
 &\lim_{\delta\downarrow0}\sup_{v\in\mathcal V}
 \sup_{\substack{s,t\in[0,T],\ |s-t|\leq\delta\\(x,\lambda)\in\mathcal K}}
 \mathbb P^0\left(\sup_{0\leq r\leq T-\max\{s,t\}}
 |X_r^{0,s,x,\lambda;v,M}-X_r^{0,t,x,\lambda;v,M}|>\varepsilon\right)=0,
\end{aligned}
 \label{eq:temporal-path-probability}
\end{equation}
\begin{equation}
\begin{aligned}
 &\lim_{\delta\downarrow0}\sup_{v\in\mathcal V}
 \sup_{\substack{s,t\in[0,T],\ |s-t|\leq\delta\\(x,\lambda)\in\mathcal K}}
 \mathbb P^0\left(
 |X_{T-s}^{0,s,x,\lambda;v,M}-X_{T-t}^{0,t,x,\lambda;v,M}|
       +|\Lambda_{T-s}^{0,\lambda}-\Lambda_{T-t}^{0,\lambda}|>\varepsilon\right)=0.
\end{aligned}
 \label{eq:temporal-terminal-probability}
\end{equation}
\end{lemma}

\begin{proof}
The tail bounds~\eqref{eq:localization-tails} hold in elapsed time,
uniformly over starting times and policies. We use these bounds to
remove the common stop in~\eqref{eq:localized-temporal-comparison}
in Lemma~\ref{lem:localized-temporal-comparison}. The probability
in~\eqref{eq:temporal-path-probability} is therefore at most
\[
 C_{\mathcal K}R^{-2}
 +C_{M,R,\mathcal K}K^{-2}
 +C_{M,R}\varepsilon^{-2}\eta_{M,K}(|s-t|).
\]
Choose $R$, then $K$, then $|s-t|$, in this order.

For the terminal comparison suppose $s\leq t$ and put $b=T-t$,
$\delta=t-s$. On the same elapsed-time space,
\begin{equation}
 |X_{T-s}^{0,s,x,\lambda;v,M}-X_{T-t}^{0,t,x,\lambda;v,M}|
 \leq|X_{b+\delta}^{0,s,x,\lambda;v,M}-X_b^{0,s,x,\lambda;v,M}|
 +|X_b^{0,s,x,\lambda;v,M}-X_b^{0,t,x,\lambda;v,M}|.
\label{eq:terminal-path-split}
\end{equation}
Here the intensity stop in elapsed time is
$\tau_R=\inf\{r\in[0,T-s]:\Lambda_r^{0,\lambda}\geq R\}\wedge(T-s)$.
For the time-translated coefficients, the increment estimate~\eqref{eq:truncated-increments} of Lemma~\ref{lem:truncated-moments} yields
\[
 \mathbb E^0|X_{(b+\delta)\wedge\tau_R}^{0,s,x,\lambda;v,M}
                  -X_{b\wedge\tau_R}^{0,s,x,\lambda;v,M}|^2
 \leq C_{M,R,\mathcal K}\delta,
\]
which implies
\begin{equation}
 \mathbb P^0\left(|X_{b+\delta}^{0,s,x,\lambda;v,M}
                    -X_b^{0,s,x,\lambda;v,M}|>\varepsilon\right)
 \leq C_{\mathcal K}R^{-2}
                  +C_{M,R,\mathcal K}\varepsilon^{-2}\delta.
 \label{eq:terminal-short-interval}
\end{equation}
For the intensity, use~\eqref{eq:elapsed-state} and its compensator to write
\[
 \Lambda_{b+\delta}^{0,\lambda}-\Lambda_b^{0,\lambda}
 =\int_b^{b+\delta}
      [\alpha\lambda_\infty+(\beta-\alpha)\Lambda_{r-}^{0,\lambda}]\,\dd r
       +\beta\int_{(b,b+\delta]\times E}\widetilde N^{0,\lambda}(\dd r,\dd z).
\]
The Cauchy--Schwarz inequality, the martingale isometry
and~\eqref{eq:intensity-moments} yield
\begin{equation}
\begin{aligned}
 \mathbb E^0|\Lambda_{b+\delta}^{0,\lambda}-\Lambda_b^{0,\lambda}|^2
 &\leq C\delta\int_b^{b+\delta}(1+\mathbb E^0|\Lambda_r^{0,\lambda}|^2)\,\dd r
                      +2\beta^2\int_b^{b+\delta}\mathbb E^0 \Lambda_r^{0,\lambda}\,\dd r\\
 &\leq C_{\mathcal K}(\delta^2+\delta).
\end{aligned}
\label{eq:intensity-short-interval}
\end{equation}
In view of~\eqref{eq:temporal-path-probability},
\eqref{eq:terminal-path-split}, \eqref{eq:terminal-short-interval} and~\eqref{eq:intensity-short-interval},
we obtain~\eqref{eq:temporal-terminal-probability} by letting
$\delta\downarrow0$ first and then $R\to\infty$.
This also covers $t=T$.
The case $t<s$ is symmetric.
\end{proof}

On $[0,T]\times\mathbb R^n\times\mathbb R^+$,
we use the product metric $|s-t|+|x-x'|+|\lambda-\mu|$ for points
$(s,x,\lambda)$ and $(t,x',\mu)$.

\begin{proposition}[Equicontinuity of truncated costs]
\label{prop:truncated-cost-continuity}
Suppose Assumptions~\ref{ass:state-coefficients} and~\ref{ass:costs} hold.
For fixed $M\geq1$ and every compact
$\mathcal Q\subset[0,T]\times \mathbb R^n\times\mathbb R^+$,
\begin{equation}
\begin{aligned}
 &\lim_{\delta\downarrow0}\sup_{v\in\mathcal V}
 \sup_{\substack{(s,x,\lambda),(t,x',\mu)\in\mathcal Q\\
 |s-t|+|x-x'|+|\lambda-\mu|\leq\delta}}
 |\mathcal J^M(s,x,\lambda;v)-\mathcal J^M(t,x',\mu;v)|=0.
\end{aligned}
\label{eq:truncated-cost-equicontinuity}
\end{equation}
Consequently $V^M\in C_b([0,T]\times \mathbb R^n\times\mathbb R^+)$.
\end{proposition}

\begin{proof}
Fix a compact set $\mathcal Q$ of initial points and choose
$K_0,\lambda_*,\lambda^*>0$ such that $|x|\le K_0$ and
$\lambda_*\le\lambda\le\lambda^*$ on $\mathcal Q$. For
$R>\max\{\lambda^*,\lambda_\infty\}$ and $K>K_0$, set
$D_{R,K}=\{|x|\le K\}\times[\lambda_*e^{-\alpha T},R].$
Let $\omega_{f,R,K}$ and $\omega_{h,R,K}$ be the uniform
continuity moduli on $[0,T]\times D_{R,K}\times U$ and
$D_{R,K}$, respectively.

For $(s,x,\lambda),(t,x',\mu)\in\mathcal Q$, consider the
two truncated systems under the same elapsed-time policy $v$.
Set
\[
\begin{aligned}
 \mathcal D
 &:=\sup_{0\le r\le T-\max\{s,t\}}
 \bigl(|X_r^{0,s,x,\lambda;v,M}-X_r^{0,t,x',\mu;v,M}|
       +|\Lambda_r^{0,\lambda}-\Lambda_r^{0,\mu}|\bigr)\\
 &\quad+|X_{T-s}^{0,s,x,\lambda;v,M}-X_{T-t}^{0,t,x',\mu;v,M}|
       +|\Lambda_{T-s}^{0,\lambda}-\Lambda_{T-t}^{0,\mu}|.
\end{aligned}
\]
We combine Proposition~\ref{prop:spatial-probability-continuity}
and Lemma~\ref{lem:temporal-probability-continuity} through the
intermediate point $(t,x,\lambda)$ in the compact product of the
projections of $\mathcal Q$. Thus, for every $\varepsilon>0$,
\[
    \lim_{\delta\downarrow0}
    \sup_{\substack{(s,x,\lambda),(t,x',\mu)\in\mathcal Q\\|s-t|+|x-x'|+|\lambda-\mu|\le\delta}}
    \sup_v\mathbb P^0(\mathcal D>\varepsilon)=0.
\]
Let $A_{R,K}$ be the event that both paths stay in $D_{R,K}$.
Applying Proposition~\ref{prop:intensity-construction} and
Lemma~\ref{lem:truncated-moments} to each time-translated
system over its own horizon, as in~\eqref{eq:localization-tails}, we have
$\mathbb P^0(A_{R,K}^c) \le C_{\mathcal Q}R^{-2} +C_{M,R,\mathcal Q}K^{-2}.$
We split the cost difference over
$A_{R,K}\cap\{\mathcal D\le\varepsilon\}$ and its complement:
\begin{equation}
\begin{aligned}
    |\mathcal J^M(s,x,\lambda;v)-\mathcal J^M(t,x',\mu;v)|
    &\le T\omega_{f,R,K}(|s-t|+\varepsilon)
       +\omega_{h,R,K}(\varepsilon)+\|f\|_\infty|s-t|\\
    &\quad+2B\left[
         C_{\mathcal Q}R^{-2}
         +C_{M,R,\mathcal Q}K^{-2}
         +\mathbb P^0(\mathcal D>\varepsilon)\right].
\end{aligned}
\label{eq:spatial-cost-split}
\end{equation}
Take the supremum in~\eqref{eq:spatial-cost-split} over
$v\in\mathcal V$ and all pairs of points in $\mathcal Q$ with
$|s-t|+|x-x'|+|\lambda-\mu|\le\delta$. We obtain
\eqref{eq:truncated-cost-equicontinuity} by letting
$\delta\downarrow0$, $\varepsilon\downarrow0$, $K\uparrow\infty$
and $R\uparrow\infty$, in that order. Finally,
\[
    |V^M(s,x,\lambda)-V^M(t,x',\mu)|
    \le\sup_v|\mathcal J^M(s,x,\lambda;v)-\mathcal J^M(t,x',\mu;v)|,
    \quad |V^M(s,x,\lambda)|\le B.
\]
\end{proof}

We can now state our first main result.

\begin{theorem}
\label{thm:value-continuity}
Under Assumptions~\ref{ass:state-coefficients} and~\ref{ass:costs},
\begin{equation}
 V\in C_b([0,T]\times \mathbb R^n\times\mathbb R^+),\quad V(T,x,\lambda)=h(x,\lambda).
 \label{eq:value-continuity}
\end{equation}
In fact, for every compact $\mathcal Q\subset[0,T]\times \mathbb R^n\times\mathbb R^+$,
\begin{equation}
\begin{aligned}
 &\lim_{\delta\downarrow0}\sup_{v\in\mathcal V}
 \sup_{\substack{(s,x,\lambda),(t,x',\mu)\in\mathcal Q\\
 |s-t|+|x-x'|+|\lambda-\mu|\leq\delta}}
 |\mathcal J(s,x,\lambda;v)-\mathcal J(t,x',\mu;v)|=0.
\end{aligned}
\label{eq:original-cost-equicontinuity}
\end{equation}
\end{theorem}

\begin{proof}
According to~\eqref{eq:uniform-cost-approximation}, in elapsed time we have
\[
 \sup_{(s,x,\lambda)\in\mathcal Q}\sup_{v\in\mathcal V}
 |\mathcal J(s,x,\lambda;v)-\mathcal J^M(s,x,\lambda;v)|
 \leq C_{\mathcal Q}B\,m(E\setminus E_M).
\]
For any two starting points in $\mathcal Q$, the triangle inequality
therefore gives
\[
 |\mathcal J(s,x,\lambda;v)-\mathcal J(t,x',\mu;v)|
 \leq2C_{\mathcal Q}B\,m(E\setminus E_M)+|\mathcal J^M(s,x,\lambda;v)
                       -\mathcal J^M(t,x',\mu;v)|.
\]
For each fixed $M$, Proposition~\ref{prop:truncated-cost-continuity}
shows that the supremum of the last term over the policies
and initial data in~\eqref{eq:original-cost-equicontinuity}
tends to zero as $\delta\downarrow0$.
Letting $M\to\infty$, we obtain~\eqref{eq:original-cost-equicontinuity}.

Since the policy class $\mathcal V$ in~\eqref{eq:elapsed-value}
is independent of the initial data, we have
\[
 |V(s,x,\lambda)-V(t,x',\mu)|
 \leq\sup_{v\in\mathcal V}
 |\mathcal J(s,x,\lambda;v)-\mathcal J(t,x',\mu;v)|.
\]
Thus~\eqref{eq:original-cost-equicontinuity} implies continuity of $V$. Its boundedness
and terminal value were proved in
\eqref{eq:cost-bound}--\eqref{eq:terminal-value}.
\end{proof}

\begin{remark}[Bounded costs and localization]
Boundedness of the costs is used on the omitted-mark event
and the localization complements. For unbounded costs, these
arguments would require additional uniform integrability estimates.
\end{remark}

\section{Dynamic Programming Principle}
\label{sec:dpp}

We establish the deterministic-time DPP and extend it to stopping times via the submartingale argument of Goldys and Wu~\cite[Section~4]{GoldysWu2016}.

\subsection{Conditional continuation and control concatenation}
\label{subsec:deterministic-conditioning}

Recall the elapsed-time probability space
$(\Omega^0,\mathcal F^0,\mathbb P^0)$ from
Section~\ref{subsec:spatial-stability}, with noises
$(W^0,\Pi^0)$, raw filtration $(\mathcal F_r^{\mathrm{el},\mathrm{raw}})_{r\geq0}$,
and policy class $\mathcal V$. The underlying canonical spaces,
equipped with their raw Borel sigma-fields, are standard Borel.
For the Poisson coordinate, one may use the
product of the configuration spaces over the height slabs
$(j-1,j]$, $j\geq1$.

We use the raw predictable representatives introduced in
Section~\ref{sec:formulation}.
A measurable version of the state path can be chosen as a Borel
functional of the noise increments after $s$, with values in the
space of c\`adl\`ag paths. At each deterministic time it agrees almost surely
with the corresponding adapted state. In the conditioning
argument, these equalities need hold only for the fixed initial
condition, control and cut under consideration. The conditional
identities on the raw space extend to the augmented filtration.

Fix $s\leq t\leq T$. Given an old history $\omega$ and a fresh
elapsed-time noise path $\omega'$, let $\omega\otimes_t\omega'$
retain the old Brownian path and Poisson points through $t$.
After $t$, append the fresh Brownian increments and fresh Poisson
points, with strictly positive elapsed times. Thus
\[
\begin{aligned}
 W_{t+r}(\omega\otimes_t\omega')&=W_t(\omega)+W_r^0(\omega'),\\
 \Pi((t,t+r]\times A)(\omega\otimes_t\omega')
                             &=\Pi^0((0,r]\times A)(\omega').
\end{aligned}
\]
Here $A\subset E\times\mathbb R^+$ has finite intensity. These
are Borel concatenations. Independent increments give, for every
bounded or nonnegative Borel functional $F$ of the driving noise increments after $s$,
\begin{equation}
 \mathbb E[F\mid\mathcal F_t^s](\omega)
 =\int F(\omega\otimes_t\omega')\,\mathbb P^0(\dd\omega')
 \quad\text{almost surely},
 \label{eq:noise-disintegration}
\end{equation}
where we extend the identity from cylinder sets to bounded Borel
functionals by the monotone class theorem and to nonnegative ones
by monotone convergence.

\begin{lemma}
\label{lem:deterministic-continuation}
Suppose Assumptions~\ref{ass:state-coefficients} and~\ref{ass:costs} hold.
Fix $(s,x,\lambda)\in[0,T]\times\mathbb R^n\times\mathbb R^+$,
$u\in\mathcal U_s$ and a deterministic time $t\in[s,T]$.
For a raw predictable version of $u$, set
\begin{equation}
 v_r^{t,\omega}(\omega')
 =u_{t+r}(\omega\otimes_t\omega'),\qquad 0<r\leq T-t,
 \label{eq:frozen-policy}
\end{equation}
and extend $v^{t,\omega}$ by a fixed action to $[0,T]$.
Then, for $\mathbb P$-a.e. $\omega$, $v^{t,\omega}\in\mathcal V$ and
\begin{equation}
\mathbb E\left[\left.
 \int_t^T f(r,X_r^u,\Lambda_r,u_r)\,\dd r+h(X_T^u,\Lambda_T)
                         \right|\mathcal F_t^s\right](\omega)
=\mathcal J\bigl(t,X_t^u(\omega),\Lambda_t(\omega);
                                      v^{t,\omega}\bigr).
\label{eq:deterministic-continuation}
\end{equation}
Moreover, for each deterministic $a\in[t,T]$ and bounded Borel
$\psi:\mathbb R^n\times\mathbb R^+\to\mathbb R$, we have, for $\mathbb P$-a.e. $\omega$,
\begin{equation}
\label{eq:conditional-intermediate-cost}
\begin{aligned}
 &\mathbb E\left[\left.
 \int_t^a f(r,X_r^u,\Lambda_r,u_r)\,\dd r
           +\psi(X_a^u,\Lambda_a)\right|\mathcal F_t^s\right](\omega)\\
 &=\mathbb E^0\left[
 \int_0^{a-t} f(t+r,X_r^0,\Lambda_r^0,v_r^{t,\omega})\,\dd r
                 +\psi(X_{a-t}^0,\Lambda_{a-t}^0)\right],
\end{aligned}
\end{equation}
where $(X^0,\Lambda^0)$ on the right is the restarted system with initial
state $(X_t^u(\omega),\Lambda_t(\omega))$ and policy
$v^{t,\omega}$.
\end{lemma}

\begin{proof}
For a raw predictable rectangle $(a,b]\times A$, its section after $t$
is predictable in the fresh filtration: the event is fixed if $a\leq t$
and measurable at elapsed time $a-t$ otherwise. A monotone class argument shows that the policy in~\eqref{eq:frozen-policy}
belongs to $\mathcal V$. For $0\leq r\leq T-t$, write
\[
 (\overline X_r(\omega'),\overline\Lambda_r(\omega'))
 =(X_{t+r}^u,\Lambda_{t+r})(\omega\otimes_t\omega').
\]
Let $D$ be a countable dense subset of $[t,T]$ containing both endpoints.
We apply~\eqref{eq:noise-disintegration} to adapted versions at the times
in $D$. By right-continuity of the paths and the fresh filtration,
the sections are adapted and start at $(X_t^u(\omega),\Lambda_t(\omega))$
for $\mathbb P$-a.e. $\omega$.

For the Brownian integral, fix $K\geq1$ and set
\[
 \tau_K^X=\inf\{r\in[t,T]:|X_r^u|\geq K\}\wedge T,\quad
 H_r=\mathbf1_{\{t<r\leq\tau_K^X\}}
       \sigma(r,X_{r-}^u,u_r).
\]
Then
$\mathbb E\int_t^T\|H_r\|_{\mathrm{HS}}^2\,\dd r \leq L^2(1+K)^2(T-t).$
We use an $\mathbb F^{s,\mathrm{raw}}$-predictable version of $H$.
By~\eqref{eq:noise-disintegration} and Fubini's theorem, this leaves
its sections unchanged $\dd r\otimes\mathbb P^0$-a.e. for $\mathbb P$-a.e. $\omega$.
Let $H^j$ be elementary $\mathbb F^{s,\mathrm{raw}}$-predictable processes such that
$\sum_j\mathbb E\int_t^T \|H_r^j-H_r\|_{\mathrm{HS}}^2\,\dd r<\infty$.
For $G\in\{H,H^j,H^j-H\}$, write
\[
 G_r^{t,\omega}(\omega')=G_{t+r}(\omega\otimes_t\omega'),
 \qquad I_q(G)=\int_t^{t+q}G_r\,\dd W_r.
\]
We choose a continuous version of $I_\cdot(G)$ that is a Borel functional
of the increments after $s$. For $H^{j,t,\omega}=(H^j)^{t,\omega}$, we have
\[
 I_q(H^j)(\omega\otimes_t\omega')
 =\left(\int_0^q H_r^{j,t,\omega}\,\dd W^0_r\right)(\omega').
\]
Doob's inequality controls the approximation error:
\[
 \sum_{j\geq1}\mathbb E\sup_{0\leq q\leq T-t}
 |I_q(H^j-H)|^2
 \leq4\sum_{j\geq1}\mathbb E\int_t^T
                 \|H_r^j-H_r\|_{\mathrm{HS}}^2\,\dd r<\infty.
\]
By~\eqref{eq:noise-disintegration} and Tonelli's theorem, for
$\mathbb P$-a.e. $\omega$, we get
\[
\begin{aligned}
 &\sum_{j\geq1}\mathbb E^0\sup_{0\leq q\leq T-t}
 |I_q(H^j-H)(\omega\otimes_t\omega')|^2<\infty,\\
 &\sum_{j\geq1}\mathbb E^0\int_0^{T-t}
       \|H_r^{j,t,\omega}-H_r^{t,\omega}\|_{\mathrm{HS}}^2\,\dd r<\infty,\\
 &\sum_{j\geq1}\mathbb E^0\sup_{0\leq q\leq T-t}
 \left|\int_0^q(H_r^{j,t,\omega}-H_r^{t,\omega})\,\dd W^0_r\right|^2\\
 &\leq4\sum_{j\geq1}\mathbb E^0\int_0^{T-t}
 \|H_r^{j,t,\omega}-H_r^{t,\omega}\|_{\mathrm{HS}}^2\,\dd r<\infty.
\end{aligned}
\]
Consequently, for $\mathbb P$-a.e. $\omega$,
\[
 \sup_{0\leq q\leq T-t}
 \left|I_q(H)(\omega\otimes_t\omega')
               -\left(\int_0^q H_r^{t,\omega}\,\dd W^0_r\right)(\omega')\right|=0,
 \quad\mathbb P^0\text{-almost surely}.
\]
A countable intersection gives this identity simultaneously for all integers $K\geq1$.

By Proposition~\ref{prop:state-wellposedness} and~\eqref{eq:noise-disintegration},
for $\mathbb P$-a.e. $\omega$ and $\mathbb P^0$-a.e. $\omega'$,
\[
 \sup_{0\leq r\leq T-t}|\overline X_r(\omega')|<\infty,
 \qquad \tau_K^X(\omega\otimes_t\omega')=T
 \quad\text{for all sufficiently large }K.
\]
Consistency of the stopped integrals gives, simultaneously for $0\leq q\leq T-t$,
\begin{equation}
\label{eq:conditional-brownian-integral}
 \left(\int_t^{t+q}
       \sigma(r,X_{r-}^u,u_r)\,\dd W_r\right)
                        (\omega\otimes_t\omega')
=\left(\int_0^q
       \sigma(t+r,\overline X_{r-},v_r^{t,\omega})\,\dd W^0_r\right)(\omega'),
 \quad \mathbb P^0\text{-a.s.}
\end{equation}

In view of~\eqref{eq:noise-disintegration}, for $\mathbb P$-a.e. $\omega$,
the state equations evaluated at $\omega\otimes_t\omega'$ hold
$\mathbb P^0$-a.s. simultaneously on $D$ and hence on $[t,T]$
by right-continuity. Shifting the time integrals and finite jump sums
and using~\eqref{eq:conditional-brownian-integral}, we obtain
\begin{equation}
\left\{
\begin{aligned}
    \overline X_q
    &=X_t^u(\omega)+\int_0^q g(t+r,\overline X_{r-},v_r^{t,\omega})\,\dd r+\int_0^q
      \sigma(t+r,\overline X_{r-},v_r^{t,\omega})\,\dd W^0_r\\
    &\quad+\int_{(0,q]\times E}
      \gamma(t+r,\overline X_{r-},v_r^{t,\omega},z)\,
      \overline N(\dd r,\dd z),\\
       \overline\Lambda_q
    &=\Lambda_t(\omega)+\alpha\int_0^q(\lambda_\infty-\overline\Lambda_r)\,\dd r
      +\beta\overline N((0,q]\times E),
\end{aligned}
\right.
\label{eq:conditional-state-equations}
\end{equation}
where $ \overline N(\dd r,\dd z)
    =\int_0^\infty
      \mathbf1_{\{\theta\le\overline\Lambda_{r-}\}}\,\Pi^0(\dd r,\dd z,\dd\theta)$. Pathwise uniqueness in Propositions~\ref{prop:intensity-construction}
and~\ref{prop:state-wellposedness}, applied on the fresh noise space to~\eqref{eq:conditional-state-equations},
identifies these processes with the system under $v^{t,\omega}$ starting from
the state $X_t^u(\omega)$ and intensity $\Lambda_t(\omega)$.
Hence \eqref{eq:noise-disintegration} gives
\[
\begin{aligned}
    &\mathbb E\left[
       \left.\int_t^T f(r,X_r^u,\Lambda_r,u_r)\,\dd r
       +h(X_T^u,\Lambda_T)\right|\mathcal F_t^s\right](\omega)\\
    &=\mathbb E^0\left[
       \int_0^{T-t} f(t+r,\overline X_r,\overline\Lambda_r,
                       v_r^{t,\omega})\,\dd r
       +h(\overline X_{T-t},\overline\Lambda_{T-t})\right]\\
    &=\mathcal J(t,X_t^u(\omega),\Lambda_t(\omega);v^{t,\omega}).
\end{aligned}
\]
The same argument with terminal time $a$ and terminal cost $\psi$
proves~\eqref{eq:conditional-intermediate-cost}.
\end{proof}

\begin{lemma}
\label{lem:countable-policies}
Suppose Assumptions~\ref{ass:state-coefficients} and~\ref{ass:costs} hold.
For every $\varepsilon>0$, there exist policies
$(v^k)_{k\geq1}\subset\mathcal V$ and a countable Borel partition
$(D_k)_{k\geq1}$ of $[0,T]\times\mathbb R^n\times\mathbb R^+$ such that,
with $j_k(t,x,\lambda)=\mathcal J(t,x,\lambda;v^k)$,
\begin{equation}
\label{eq:near-optimal-index}
 V(t,x,\lambda)\leq j_k(t,x,\lambda)
 \leq V(t,x,\lambda)+\varepsilon,\quad (t,x,\lambda)\in D_k.
\end{equation}
\end{lemma}

\begin{proof}
Fix a point $(t,x,\lambda)\in[0,T]\times \mathbb R^n\times\mathbb R^+$. By
\eqref{eq:elapsed-value}, choose a policy $v$ satisfying
$\mathcal J(t,x,\lambda;v) \leq V(t,x,\lambda)+\frac{\varepsilon}{2}.$
Both $\mathcal J(\cdot;v)$ and $V$ are continuous by
Theorem~\ref{thm:value-continuity}. Hence there is an open
neighborhood $O$ of $(t,x,\lambda)$, relative to $[0,T]\times \mathbb R^n\times\mathbb R^+$,
such that, for every $(r,y,\mu)\in O$,
\[
\begin{aligned}
 \mathcal J(r,y,\mu;v)-V(r,y,\mu)
 &\leq |\mathcal J(r,y,\mu;v)-\mathcal J(t,x,\lambda;v)|+\mathcal J(t,x,\lambda;v)-V(t,x,\lambda)\\
 &\quad+|V(t,x,\lambda)-V(r,y,\mu)|\\
 &\leq\varepsilon .
\end{aligned}
\]
Second countability yields a countable subcover $(O_k)_{k\geq1}$ of $[0,T]\times\mathbb R^n\times\mathbb R^+$. Denote by $v^k$ the
policy associated with $O_k$. Define
$D_1=O_1,\; D_k=O_k\setminus\bigcup_{i<k}O_i,\; k\geq2.$
Then
$D_i\cap D_k=\varnothing\;(i\ne k),\; \bigcup_{k\geq1}D_k=[0,T]\times \mathbb R^n\times\mathbb R^+ .$
The sets are Borel and $D_k\subset O_k$, which gives
\eqref{eq:near-optimal-index}.
\end{proof}

\begin{lemma}
\label{lem:deterministic-pasting}
Suppose Assumptions~\ref{ass:state-coefficients} and~\ref{ass:costs} hold.
Fix $(s,x,\lambda)\in[0,T]\times\mathbb R^n\times\mathbb R^+$,
$u\in\mathcal U_s$ and a deterministic time $t\in[s,T]$.
Let $(A_k)_{k\geq1}$ be an $\mathcal F_t^s$-measurable partition of
$\Omega$ and $(v^k)_{k\geq1}\subset\mathcal V$. Using raw predictable
versions of the $v^k$, set
\[
 \widehat u_r(\omega)=
 \begin{cases}
 u_r(\omega),&s\leq r\leq t,\\
 v_{r-t}^k(\Theta_t\omega),&t<r\leq T,\ \omega\in A_k.
 \end{cases}
\]
Then $\widehat u\in\mathcal U_s$, $X_r^{\widehat u}=X_r^u$ for
$s\leq r\leq t$ a.s., and
\begin{equation}
\label{eq:pasted-conditional-cost}
\begin{aligned}
 &\mathbb E\left[\left.
 \int_t^T f(r,X_r^{\widehat u},\Lambda_r,\widehat u_r)\,\dd r
       +h(X_T^{\widehat u},\Lambda_T)\right|\mathcal F_t^s\right]\\
 &\qquad=\sum_{k\geq1}\mathbf1_{A_k}
                 \mathcal J(t,X_t^u,\Lambda_t;v^k)\quad\text{a.s.}
\end{aligned}
\end{equation}
\end{lemma}

\begin{proof}
We use the usual predictable concatenation, as in
Bouchard and Touzi~\cite[Proposition~5.4]{BouchardTouzi2011}.
The pullback of a predictable rectangle $(a,b]\times A$,
$A\in\mathcal F_a^{\mathrm{el},\mathrm{raw}}$, restricted to $A_k$, is
\[
 ((t+a,t+b]\cap(t,T])\times
         (A_k\cap\Theta_t^{-1}(A)),
 \quad A_k\cap\Theta_t^{-1}(A)\in\mathcal F_{t+a}^s .
\]
Since these rectangles generate the predictable sigma-field,
the same measurability holds for the shifted version of any
$v^k$.
Countable pasting is therefore predictable. The controls agree
through $t$, so pathwise uniqueness in
Proposition~\ref{prop:state-wellposedness} yields
$X_r^{\widehat u}=X_r^u$ for $s\leq r\leq t$; the intensity
is unchanged. Lemma~\ref{lem:deterministic-continuation} identifies
the conditional remaining cost on $A_k$ with
$\mathcal J(t,X_t^u,\Lambda_t;v^k)$. Countably many exceptional sets can
be removed together, proving~\eqref{eq:pasted-conditional-cost}.
\end{proof}

\subsection{Dynamic programming at deterministic and stopping times}
\label{subsec:dpp-proof}

\begin{proposition}[Deterministic-time DPP]
\label{prop:deterministic-dpp}
Suppose Assumptions~\ref{ass:state-coefficients} and~\ref{ass:costs} hold.
For every $(s,x,\lambda)\in[0,T]\times\mathbb R^n\times\mathbb R^+$
and deterministic $t\in[s,T]$,
\begin{equation}
 V(s,x,\lambda)=\inf_{u\in\mathcal U_s}
 \mathbb E\left[\int_s^t f(r,X_r^u,\Lambda_r,u_r)\,\dd r
                        +V(t,X_t^u,\Lambda_t)\right].
 \label{eq:deterministic-dpp}
\end{equation}
\end{proposition}

\begin{proof}
Put
\[
 R_t(u)=\mathbb E\left[\int_s^t f(r,X_r^u,\Lambda_r,u_r)\dd r
                              +V(t,X_t^u,\Lambda_t)\right].
\]
For $u\in\mathcal U_s$ and $\mathbb P$-a.e. $\omega$, \eqref{eq:elapsed-value} gives
\[
 \mathcal J(t,X_t^u(\omega),\Lambda_t(\omega);v^{t,\omega})
 \geq V(t,X_t^u(\omega),\Lambda_t(\omega)).
\]
Thus~\eqref{eq:deterministic-continuation} yields $J(s,x,\lambda;u)\geq R_t(u)$,
whence $V(s,x,\lambda)\geq\inf_{u\in\mathcal U_s}R_t(u)$.
For the reverse inequality, fix $u\in\mathcal U_s$ and
$\varepsilon>0$. Let
$A_k=\{(t,X_t^u,\Lambda_t)\in D_k\}$, where $D_k$ and $v^k$
are from Lemma~\ref{lem:countable-policies}. Paste these policies
after $t$ as in Lemma~\ref{lem:deterministic-pasting}, and
denote the resulting control by $\widehat u$. It follows from
\eqref{eq:pasted-conditional-cost} and~\eqref{eq:near-optimal-index} that
\[
\begin{aligned}
 V(s,x,\lambda)&\leq J(s,x,\lambda;\widehat u)\\
 &=\mathbb E\left[\int_s^t f(r,X_r^u,\Lambda_r,u_r)\dd r
       +\sum_k\mathbf1_{A_k}j_k(t,X_t^u,\Lambda_t)\right]\\
 &\leq R_t(u)+\varepsilon.
\end{aligned}
\]
Take the infimum over $u$ and let $\varepsilon\downarrow0$.
\end{proof}

For $u\in\mathcal U_s$, define the accumulated-cost process
\begin{equation}
 Q_t^u=\int_s^t f(r,X_r^u,\Lambda_r,u_r)\,\dd r
                              +V(t,X_t^u,\Lambda_t),
 \quad s\leq t\leq T.
 \label{eq:value-process}
\end{equation}

\begin{lemma}
\label{lem:value-submartingale}
Suppose Assumptions~\ref{ass:state-coefficients} and~\ref{ass:costs} hold.
For every $(s,x,\lambda)\in[0,T]\times\mathbb R^n\times\mathbb R^+$
and $u\in\mathcal U_s$, the process $Q^u$ in~\eqref{eq:value-process} is a bounded c\`adl\`ag
submartingale for $\mathbb F^s$.
\end{lemma}

\begin{proof}
Fix deterministic $s\leq r\leq t\leq T$. By~\eqref{eq:value-continuity}
in Theorem~\ref{thm:value-continuity}, $V(t,\cdot,\cdot)$ is bounded and continuous. Apply
\eqref{eq:conditional-intermediate-cost} at the cut $r$, with
$a=t$ and $\psi(x,\lambda)=V(t,x,\lambda)$. With $(X^0,\Lambda^0)$ denoting the
restarted system and $v^{r,\omega}$ its frozen policy, we have
\[
\begin{aligned}
 &\mathbb E\left[\left.\int_r^t f(a,X_a^u,\Lambda_a,u_a)\,\dd a
        +V(t,X_t^u,\Lambda_t)\right|\mathcal F_r^s\right](\omega)\\
 &=\mathbb E^0\left[\int_0^{t-r}
 f(r+a,X_a^0,\Lambda_a^0,v_a^{r,\omega})\,\dd a
                  +V(t,X_{t-r}^0,\Lambda_{t-r}^0)\right]\\
 &\geq V(r,X_r^u(\omega),\Lambda_r(\omega)),
\end{aligned}
\]
where the inequality follows from the deterministic-time DPP
\eqref{eq:deterministic-dpp} in Proposition~\ref{prop:deterministic-dpp}
at the frozen initial state.
Adding the accumulated cost on $[s,r]$, we obtain
\begin{equation}
\label{eq:submartingale-inequality}
 \mathbb E[Q_t^u\mid\mathcal F_r^s]
 \geq\int_s^r f(a,X_a^u,\Lambda_a,u_a)\,\dd a
     +V(r,X_r^u,\Lambda_r)
=Q_r^u.
\end{equation}
By~\eqref{eq:cost-bound},
\[
 |Q_t^u|
 \leq (t-s)\|f\|_\infty
       +(T-t)\|f\|_\infty+\|h\|_\infty
 =(T-s)\|f\|_\infty+\|h\|_\infty\leq B.
\]
In particular, $Q^u$ is of class $(D)$. By
Proposition~\ref{prop:state-wellposedness} and~\eqref{eq:intensity-explicit},
the state paths are right-continuous with left limits and
$\Lambda_t\geq\lambda e^{-\alpha T}$. Both $(X^u,\Lambda)$ and the accumulated cost are adapted,
so $Q^u$ is adapted as well. The continuity in
Theorem~\ref{thm:value-continuity} then gives
\[
 \lim_{a\downarrow t}V(a,X_a^u,\Lambda_a)=V(t,X_t^u,\Lambda_t),
 \quad
 \lim_{a\uparrow t}V(a,X_a^u,\Lambda_a)=V(t,X_{t-}^u,\Lambda_{t-}).
\]
Since the accumulated cost is continuous, $Q^u$ is also
right-continuous with left limits.
\end{proof}

Our second main result is the stopping-time DPP.
Proposition~\ref{prop:random-state-truncation} quantifies the truncation
error at stopping times, and Corollary~\ref{cor:martingale-optimality}
characterizes optimal controls.

\begin{theorem}[Stopping-time DPP]
\label{thm:stopping-time-dpp}
Suppose Assumptions~\ref{ass:state-coefficients} and~\ref{ass:costs} hold.
For every $(s,x,\lambda)\in[0,T]\times\mathbb R^n\times\mathbb R^+$
and any family $(\tau^u)_{u\in\mathcal U_s}$ of $\mathbb F^s$-stopping
times with $s\leq\tau^u\leq T$ a.s.,
\begin{equation}
 V(s,x,\lambda)=\inf_{u\in\mathcal U_s}
 \mathbb E\left[\int_s^{\tau^u} f(r,X_r^u,\Lambda_r,u_r)\,\dd r
             +V(\tau^u,X_{\tau^u}^u,\Lambda_{\tau^u})\right].
 \label{eq:stopping-time-dpp}
\end{equation}
In particular, one may take $\tau^u=\tau$ for all $u\in\mathcal U_s$.
\end{theorem}

\begin{proof}
According to~\eqref{eq:submartingale-inequality} in
Lemma~\ref{lem:value-submartingale} and the path properties established therein,
$Q^u$ defined in~\eqref{eq:value-process} is a bounded
right-continuous submartingale with left limits for each $u\in\mathcal U_s$.
In particular, $\sup_{s\leq t\leq T}|Q_t^u|\leq B$ almost
surely, with $B$ as in~\eqref{eq:common-cost-bound}.
Applying the optional sampling theorem~\cite{Kallenberg2021}
at $s,\tau^u,T$ and using~\eqref{eq:value-process},
\eqref{eq:terminal-value} and~\eqref{eq:cost-functional}, we obtain
\begin{equation}
\label{eq:optional-sampling-sandwich}
\begin{aligned}
 V(s,x,\lambda)&=Q_s^u\leq\mathbb E Q_{\tau^u}^u=\mathbb E\left[\int_s^{\tau^u} f(r,X_r^u,\Lambda_r,u_r)\,\dd r
             +V(\tau^u,X_{\tau^u}^u,\Lambda_{\tau^u})\right]\\
             &\leq\mathbb E Q_T^u=\mathbb E\left[\int_s^T f(r,X_r^u,\Lambda_r,u_r)\,\dd r
                          +h(X_T^u,\Lambda_T)\right]=J(s,x,\lambda;u).
\end{aligned}
\end{equation}
By~\eqref{eq:value-function}, the two outer terms
in~\eqref{eq:optional-sampling-sandwich} have the same infimum
over $\mathcal U_s$. This proves~\eqref{eq:stopping-time-dpp}.
\end{proof}

\begin{remark}
Identity~\eqref{eq:stopping-time-dpp} requires no
compatibility between $\tau^u$ and $\tau^{\widehat u}$ under
pasting, since~\eqref{eq:optional-sampling-sandwich} is applied
separately to each control. It does not assert a simultaneous
conditional restart at all stopping times.
\end{remark}

\begin{proposition}[Random-state truncation estimate]
\label{prop:random-state-truncation}
Suppose Assumptions~\ref{ass:state-coefficients} and~\ref{ass:costs} hold.
Fix $(s,x,\lambda)\in[0,T]\times\mathbb R^n\times\mathbb R^+$
and $M\geq1$. For any family $(\tau^u)_{u\in\mathcal U_s}$ of
$\mathbb F^s$-stopping times with $s\leq\tau^u\leq T$ a.s.,
using the same $\tau^u$ in both systems, we have
\begin{equation}
 \sup_{u\in\mathcal U_s}\mathbb E\left|
 V^M(\tau^u,X_{\tau^u}^{M,u},\Lambda_{\tau^u})
            -V(\tau^u,X_{\tau^u}^u,\Lambda_{\tau^u})\right|
 \leq CB(1+\lambda)m(E\setminus E_M).
 \label{eq:random-state-truncation}
\end{equation}
Consequently the truncated DPP converges to
\eqref{eq:stopping-time-dpp} as $M\to\infty$.
\end{proposition}

\begin{proof}
Recall the omitted-mark event
$A_M=\{N((s,T]\times(E\setminus E_M))\geq1\}$
and the cost bound $B$ in~\eqref{eq:common-cost-bound}.
According to~\eqref{eq:agreement-on-retained-marks} in
Proposition~\ref{prop:uniform-cost-approximation}, for the same control $u$,
the two state paths agree on $A_M^c$.
We use~\eqref{eq:uniform-cost-approximation} at the random arguments.
Together with~\eqref{eq:intensity-moments} and
\eqref{eq:omitted-mark-probability}, this yields
\[
\begin{aligned}
 \mathbb E\left|
 V^M(\tau^u,X_{\tau^u}^{M,u},\Lambda_{\tau^u})
 -V(\tau^u,X_{\tau^u}^u,\Lambda_{\tau^u})\right|
 &\leq CBm(E\setminus E_M)
         \mathbb E(1+\Lambda_{\tau^u})+2B\mathbb P(A_M)\\
 &\leq CB(1+\lambda)m(E\setminus E_M).
\end{aligned}
\]
Taking the supremum over $u\in\mathcal U_s$ proves~\eqref{eq:random-state-truncation}. In view of
\eqref{eq:truncated-jump-bounds}, the truncated model satisfies
Assumption~\ref{ass:state-coefficients}. Theorem~\ref{thm:stopping-time-dpp}
therefore applies to it, with the same costs.
Write
\[
\begin{aligned}
 R_{\tau^u}^M(u)&=\mathbb E\bigg[\int_s^{\tau^u}
f(r,X_r^{M,u},\Lambda_r,u_r)\dd r+V^M(\tau^u,X_{\tau^u}^{M,u},\Lambda_{\tau^u})\bigg],\\
 R_{\tau^u}(u)&=\mathbb E\bigg[\int_s^{\tau^u}
 f(r,X_r^u,\Lambda_r,u_r)\dd r+V(\tau^u,X_{\tau^u}^u,\Lambda_{\tau^u})\bigg].
\end{aligned}
\]
Therefore,
\begin{equation*}
\begin{aligned}
 \sup_u|R_{\tau^u}^M(u)-R_{\tau^u}(u)|
 &\leq2T\|f\|_\infty\mathbb P(A_M)
       +CB(1+\lambda)m(E\setminus E_M)\\
 &\leq CB(1+\lambda)m(E\setminus E_M)\longrightarrow0,\\
 \left|\inf_uR_{\tau^u}^M(u)-\inf_uR_{\tau^u}(u)\right|
 &\leq\sup_u|R_{\tau^u}^M(u)-R_{\tau^u}(u)|\longrightarrow0,\\
 V(s,x,\lambda)
 &=\lim_{M\to\infty}V^M(s,x,\lambda)
   =\lim_{M\to\infty}\inf_uR_{\tau^u}^M(u)
   =\inf_uR_{\tau^u}(u).
\end{aligned}
\end{equation*}
\end{proof}

\begin{corollary}[Martingale characterization]
\label{cor:martingale-optimality}
Suppose Assumptions~\ref{ass:state-coefficients} and~\ref{ass:costs} hold.
Fix $(s,x,\lambda)\in[0,T]\times\mathbb R^n\times\mathbb R^+$.
For $u^*\in\mathcal U_s$,
\[
 J(s,x,\lambda;u^*)=V(s,x,\lambda)
 \quad\Longleftrightarrow\quad
 Q^{u^*}\text{ is an }\mathbb F^s\text{-martingale}.
\]
If $u\in\mathcal U_s$ and $J(s,x,\lambda;u)\leq V(s,x,\lambda)+\varepsilon$
for some $\varepsilon\geq0$, then for every $\mathbb F^s$-stopping time
$\tau\in[s,T]$,
\begin{equation*}
 0\leq\mathbb E Q_\tau^u-V(s,x,\lambda)\leq\varepsilon.
\end{equation*}
\end{corollary}

\begin{proof}
By Lemma~\ref{lem:value-submartingale}, $Q^u$ is a bounded
submartingale. If $u^*$ is optimal, then for $s\leq r\leq t\leq T$,
we deduce from~\eqref{eq:value-process}, \eqref{eq:terminal-value}
and~\eqref{eq:value-function} that
\[
\begin{aligned}
 V(s,x,\lambda)
 &=\mathbb E Q_s^{u^*}
 \leq\mathbb E Q_r^{u^*}\leq\mathbb E Q_t^{u^*}\\
 &\leq\mathbb E Q_T^{u^*}=J(s,x,\lambda;u^*)=V(s,x,\lambda).
\end{aligned}
\]
The nonnegative conditional increment therefore has mean zero.
The converse follows by taking expectations at $T$. For an
$\varepsilon$-optimal control, we use the same optional sampling
bound~\eqref{eq:optional-sampling-sandwich}:
\[
 0\leq\mathbb E Q_\tau^u-V(s,x,\lambda)
 \leq J(s,x,\lambda;u)-V(s,x,\lambda)\leq\varepsilon.
\]
\end{proof}

\section{Approximation and Near-Optimal Feedback Controls}
\label{sec:feedback-approximation}

Although the DPP in Section~\ref{sec:dpp} holds for all predictable
controls, we now seek implementable policies. To this end, we approximate
these controls by policies
that are updated only at deterministic sampling times. The state
equation is not discretized: on each sampling interval it is solved
with a constant action. We then apply a feedback obtained from the
truncated problem to the original system.

The control approximation is motivated by Bondi and
Priola~\cite[Section~5]{BondiPriola2024}. For quantitative results
on piecewise constant policies in diffusion models, see
Jakobsen, Picarelli and Reisinger~\cite{JakobsenPicarelliReisinger2019}.
Bonnans, Gianatti and Silva~\cite{BonnansGianattiSilva2019}
show that optimal discrete-time feedback controls obtained using
an Euler scheme form a minimizing sequence for the continuous-time
problem. In contrast, we discretize only the control update times.
Khabou and Coutin~\cite{KhabouCoutin2026}
construct a strong discrete-time approximation of marked Hawkes
risk processes using a common Poisson embedding.

\subsection{Control approximation and convergence of grid values}
\label{subsec:feedback-control-stability}

Recall that $X^{M,u}$ and $J^M(s,x,\lambda;u)$ are obtained
from the original system by replacing $\gamma$ with $\gamma^M$
as in~\eqref{eq:mark-truncation}--\eqref{eq:truncated-cost}.
The arrival process and the intensity are unchanged, and $B$
is the cost bound~\eqref{eq:common-cost-bound}.
Replace the metric of $U$ by its minimum with one, and denote
the resulting metric by $d_U$. For $u,v\in\mathcal U_s$, set
$d_{\mathcal U_s}(u,v)=\mathbb E\int_s^T d_U(u_r,v_r)\,\dd r.$
Since $d_U\leq1$, convergence in this metric is equivalent to
convergence in measure with respect to $\dd r\otimes\mathbb P$.

\begin{lemma}
\label{lem:feedback-control-stability}
Suppose Assumptions~\ref{ass:state-coefficients} and~\ref{ass:costs} hold.
Fix $s\in[0,T]$ and a compact set $\mathcal K\subset \mathbb R^n\times\mathbb R^+$.
Let $u^j,u\in\mathcal U_s$ satisfy $d_{\mathcal U_s}(u^j,u)\to0$.
Then, for every $\varepsilon>0$,
\begin{equation}
\label{eq:feedback-state-control-stability}
 \lim_{j\to\infty}\sup_{(x,\lambda)\in\mathcal K}
 \mathbb P\left(
 \sup_{s\leq r\leq T}
 |X_r^{s,x,\lambda;u^j}-X_r^{s,x,\lambda;u}|>\varepsilon
 \right)=0.
\end{equation}
Moreover,
\begin{equation}
\label{eq:feedback-cost-control-stability}
 \lim_{j\to\infty}\sup_{(x,\lambda)\in\mathcal K}
 |J(s,x,\lambda;u^j)-J(s,x,\lambda;u)|=0.
\end{equation}
The same holds for $(X^M,J^M)$ with fixed $M\geq1$.
\end{lemma}

\begin{proof}
Fix $M\geq1$. Write $X^{M,j}$ and $X^M$ for the truncated
states under $u^j$ and $u$, starting from the same $(x,\lambda)$.
Their intensities and arrival measures coincide. Choose
$R>\max\{\lambda_\infty,\sup_{(x,\lambda)\in\mathcal K}\lambda\}$ and
$K>\sup_{(x,\lambda)\in\mathcal K}|x|$, and put
\[
 \tau_R=\inf\{r\in[s,T]:\Lambda_r\geq R\}\wedge T,\quad
 \tau_{R,K}^j=\tau_R\wedge
 \inf\{r\in[s,T]:|X_r^{M,j}|\vee|X_r^M|\geq K\}.
\]
Define the squared action modulus
\[
\begin{aligned}
 \chi_{M,K}(\delta)
 =\sup_{\substack{r\in[0,T],\,|y|\leq K\\
                  a,b\in U,\,d_U(a,b)\leq\delta}}
 &\bigl[|g(r,y,a)-g(r,y,b)|^2+\|\sigma(r,y,a)-\sigma(r,y,b)\|_{\mathrm{HS}}^2\bigr]\\
 +\int_E\sup_{\substack{r\in[0,T],\,|y|\leq K\\
                  a,b\in U,\,d_U(a,b)\leq\delta}}
 &|\gamma^M(r,y,a,z)-\gamma^M(r,y,b,z)|^2\,m(\dd z).
\end{aligned}
\]
For each fixed $z$ outside the exceptional mark set, compactness
and continuity imply that the last supremum tends to zero.
It is measurable by taking the supremum over a countable dense
subset of the compact constraint set, and is bounded by
$4M^2(1+K)^2$. Hence dominated convergence gives
$\lim_{\delta\downarrow0}\chi_{M,K}(\delta)=0.$

For $s<r\leq\tau_{R,K}^j$, decompose the coefficient differences at
the common action $u_r^j$ and the common state $X_{r-}^M$.
For instance,
\[
 |g(r,X_{r-}^{M,j},u_r^j)-g(r,X_{r-}^M,u_r)|
\leq L|X_{r-}^{M,j}-X_{r-}^M|
       +|g(r,X_{r-}^M,u_r^j)-g(r,X_{r-}^M,u_r)|.
\]
The same decomposition holds for $\sigma$ and $\gamma^M$,
with Lipschitz constants $L$ and $M$, respectively. Set
\[
\begin{aligned}
 e_j(r)={}&|g(r,X_{r-}^M,u_r^j)-g(r,X_{r-}^M,u_r)|^2+\|\sigma(r,X_{r-}^M,u_r^j)-\sigma(r,X_{r-}^M,u_r)\|_{\mathrm{HS}}^2\\
 &+\int_E|\gamma^M(r,X_{r-}^M,u_r^j,z)
                     -\gamma^M(r,X_{r-}^M,u_r,z)|^2m(\dd z).
\end{aligned}
\]
On the set $d_U(u_r^j,u_r)\leq\delta$, the action error is bounded
by $\chi_{M,K}(\delta)$ up to $\tau_{R,K}^j$. On its complement it is
bounded by a constant depending on $M,K,L$. Thus
\begin{equation}
\label{eq:feedback-action-error}
\begin{aligned}
 \mathbb E\int_s^T\mathbf1_{\{r\leq\tau_{R,K}^j\}}e_j(r)\,\dd r
 &\leq T\chi_{M,K}(\delta)
   +C_{M,K,L}\mathbb E\int_s^T
                   \mathbf1_{\{d_U(u_r^j,u_r)>\delta\}}\,\dd r\\
 &\leq T\chi_{M,K}(\delta)
   +C_{M,K,L}\delta^{-1}d_{\mathcal U_s}(u^j,u).
\end{aligned}
\end{equation}

Subtracting the stopped equations, we obtain, for $s\leq q\leq t$,
\begin{equation}
\label{eq:control-stopped-difference}
\begin{aligned}
 X_{q\wedge\tau_{R,K}^j}^{M,j}-X_{q\wedge\tau_{R,K}^j}^M
 &=\int_s^{q\wedge\tau_{R,K}^j}
 [g(r,X_{r-}^{M,j},u_r^j)-g(r,X_{r-}^M,u_r)]\,\dd r\\
 &\quad+\int_s^{q\wedge\tau_{R,K}^j}
 [\sigma(r,X_{r-}^{M,j},u_r^j)-\sigma(r,X_{r-}^M,u_r)]\,\dd W_r\\
 &\quad+\int_{(s,q\wedge\tau_{R,K}^j]\times E}
 [\gamma^M(r,X_{r-}^{M,j},u_r^j,z)
 -\gamma^M(r,X_{r-}^M,u_r,z)]N(\dd r,\dd z).
\end{aligned}
\end{equation}
In view of~\eqref{eq:control-stopped-difference} and the Lipschitz
bounds in~\eqref{eq:continuous-coefficients}
and~\eqref{eq:truncated-jump-bounds}, Cauchy--Schwarz, Doob's
inequality and~\eqref{eq:stopped-jump-maximal} with $p=2$ yield
\begin{align*}
 &\mathbb E\sup_{s\leq q\leq t}|X_{q\wedge\tau_{R,K}^j}^{M,j}-X_{q\wedge\tau_{R,K}^j}^M|^2\\
 &\quad\leq C T\mathbb E\int_s^{t\wedge\tau_{R,K}^j}
 |g(r,X_{r-}^{M,j},u_r^j)-g(r,X_{r-}^M,u_r)|^2\,\dd r\\
 &\qquad+C\mathbb E\int_s^{t\wedge\tau_{R,K}^j}
 \|\sigma(r,X_{r-}^{M,j},u_r^j)-\sigma(r,X_{r-}^M,u_r)\|_{\mathrm{HS}}^2\,\dd r\\
 &\qquad+C_R\mathbb E\int_s^{t\wedge\tau_{R,K}^j}\int_E
 |\gamma^M(r,X_{r-}^{M,j},u_r^j,z)
 -\gamma^M(r,X_{r-}^M,u_r,z)|^2m(\dd z)\,\dd r\\
 &\quad\leq C_{M,R}\int_s^t \mathbb E\sup_{s\leq q\leq r}|X_{q\wedge\tau_{R,K}^j}^{M,j}-X_{q\wedge\tau_{R,K}^j}^M|^2\,\dd r\\
 &\qquad+C_{M,R}\mathbb E\int_s^t\mathbf1_{\{r\leq\tau_{R,K}^j\}}e_j(r)\,\dd r\\
 &\quad\leq C_{M,R}\int_s^t\mathbb E\sup_{s\leq q\leq r}|X_{q\wedge\tau_{R,K}^j}^{M,j}-X_{q\wedge\tau_{R,K}^j}^M|^2\,\dd r\\
 &\qquad+C_{M,R}\left[T\chi_{M,K}(\delta)
      +C_{M,K,L}\delta^{-1}d_{\mathcal U_s}(u^j,u)\right].
\end{align*}
The last step uses~\eqref{eq:feedback-action-error}, and all terms are
finite by~\eqref{eq:truncated-moments}. Gronwall's inequality now gives
\begin{equation}
\label{eq:control-gronwall}
 \mathbb E\sup_{s\leq q\leq T}|X_{q\wedge\tau_{R,K}^j}^{M,j}-X_{q\wedge\tau_{R,K}^j}^M|^2
 \leq C_{M,R}\left[T\chi_{M,K}(\delta)
      +C_{M,K,L}\delta^{-1}d_{\mathcal U_s}(u^j,u)\right].
\end{equation}

In view of~\eqref{eq:localization-tails} and~\eqref{eq:control-gronwall},
we deduce that
\[
\begin{aligned}
 &\sup_{(x,\lambda)\in\mathcal K}\mathbb P\left(
           \sup_{s\leq r\leq T}|X_r^{M,j}-X_r^M|>\varepsilon\right)\\
 &\leq C_{\mathcal K}R^{-2}
       +C_{M,R,\mathcal K}K^{-2}+C_{M,R}\varepsilon^{-2}
       \left[T\chi_{M,K}(\delta)
          +C_{M,K,L}\delta^{-1}d_{\mathcal U_s}(u^j,u)\right].
\end{aligned}
\]
Let $j\to\infty$, then $\delta\downarrow0$, $K\to\infty$ and
$R\to\infty$, in this order. This proves the truncated version
of~\eqref{eq:feedback-state-control-stability}. For each initial
condition, the same omitted-mark event
$A_M=\{N((s,T]\times(E\setminus E_M))\geq1\}$ works for both
controls. Using~\eqref{eq:agreement-on-retained-marks} and
\eqref{eq:omitted-mark-probability}, we have
\[
\begin{aligned}
 &\sup_{(x,\lambda)\in\mathcal K}\mathbb P\left(
             \sup_{s\leq r\leq T}|X_r^{u^j}-X_r^u|>\varepsilon\right)\\
 &\leq C_{\mathcal K}m(E\setminus E_M)
       +\sup_{(x,\lambda)\in\mathcal K}\mathbb P\left(
             \sup_{s\leq r\leq T}|X_r^{M,j}-X_r^M|>\varepsilon\right).
\end{aligned}
\]
Thus the state convergence follows on sending $j\to\infty$ and then $M\to\infty$.

For the cost estimate, use the continuity moduli on
\[
 D_{R,K}=\{|y|\leq K\}\times[\lambda_*e^{-\alpha T},R],
 \quad \lambda_*=\inf_{(x,\lambda)\in\mathcal K}\lambda>0,
\]
as in Section~\ref{subsec:spatial-stability}. Here
$\omega_{f,R,K}$ and $\omega_{h,R,K}$ are the uniform continuity
moduli on $[0,T]\times D_{R,K}\times U$ and $D_{R,K}$,
respectively, using the metric $d_U$ on $U$. On the event that
both paths stay in $D_{R,K}$ and their uniform distance is at most
$\delta$, split the running integral according to
$d_U(u_r^j,u_r)\leq\delta$. The tail estimate~\eqref{eq:localization-tails}
then yields
\[
\begin{aligned}
 &\sup_{(x,\lambda)\in\mathcal K}|J^M(s,x,\lambda;u^j)-J^M(s,x,\lambda;u)|\\
 &\leq T\omega_{f,R,K}(2\delta)+\omega_{h,R,K}(\delta)
       +2\|f\|_\infty\delta^{-1}d_{\mathcal U_s}(u^j,u)\\
 &\quad+2B\left[
 C_{\mathcal K}R^{-2}+C_{M,R,\mathcal K}K^{-2}
 +\sup_{(x,\lambda)\in\mathcal K}\mathbb P\left(
         \sup_{s\leq r\leq T}|X_r^{M,j}-X_r^M|>\delta\right)
 \right].
\end{aligned}
\]
For fixed $R,K,\delta$, the last supremum tends to zero as
$j\to\infty$ by the convergence of the truncated states.
Letting $\delta\downarrow0$, $K\to\infty$ and $R\to\infty$ in this
order, we obtain convergence of the truncated costs.
For the original costs,
\[
\begin{aligned}
 \sup_{(x,\lambda)\in\mathcal K}|J(s,x,\lambda;u^j)-J(s,x,\lambda;u)|
 &\leq4BC_{\mathcal K}m(E\setminus E_M)\\
 &\quad+\sup_{(x,\lambda)\in\mathcal K}|J^M(s,x,\lambda;u^j)-J^M(s,x,\lambda;u)|.
\end{aligned}
\]
The right-hand side tends to zero as $j\to\infty$ and then
$M\to\infty$, which proves~\eqref{eq:feedback-cost-control-stability}.
\end{proof}

We next approximate predictable controls on deterministic grids.

Fix $s<T$ and a deterministic partition
\[
 \pi=\{s=t_0<t_1<\cdots<t_{n_\pi}=T\},\quad
 |\pi|=\max_{0\leq k<n_\pi}(t_{k+1}-t_k).
\]
Let $\mathcal U_s^\pi$ consist of the controls
\begin{equation}
\label{eq:grid-control-class}
 u_r=\xi_k,\quad t_k<r\leq t_{k+1},\quad
 k=0,\ldots,n_\pi-1,\quad
 \xi_k\in L^0(\mathcal F_{t_k}^s;U).
\end{equation}
Here $L^0(\mathcal F_{t_k}^s;U)$ is understood modulo almost sure equality; the value at $s$ is arbitrary. Define
\[
 V^\pi(s,x,\lambda)=\inf_{u\in\mathcal U_s^\pi}J(s,x,\lambda;u),
 \quad
 V^{M,\pi}(s,x,\lambda)
       =\inf_{u\in\mathcal U_s^\pi}J^M(s,x,\lambda;u).
\]

The following density result is independent of the state and cost coefficients.

\begin{lemma}
\label{lem:grid-control-density}
Let $U$ be any compact metric action space, $s\in[0,T)$ and
$(\pi_j)_{j\geq1}$ any sequence of deterministic partitions of
$[s,T]$ with $|\pi_j|\to0$. For each $u\in\mathcal U_s$, there
exist $u^j\in\mathcal U_s^{\pi_j}$ such that
\[
 d_{\mathcal U_s}(u^j,u)\longrightarrow0.
\]
\end{lemma}

\begin{proof}
Quantizing $u$ by a finite $\eta$-net of $U$ yields a
finite-valued predictable process at distance at most $(T-s)\eta$.
With $\mu=\dd r\otimes\mathbb P$, approximate its level sets
$A_1,\ldots,A_m$ by sets $B_i$ in the algebra generated by
predictable rectangles $(a,b]\times A$, $A\in\mathcal F_a^s$,
such that $\sum_i\mu(A_i\triangle B_i)<\eta$.
Such approximation follows from finiteness of $\mu$ and the
generation of the predictable sigma-field by these rectangles.
Set $C_i=B_i\setminus\bigcup_{h<i}B_h$ for $i<m$ and
$C_m=((s,T]\times\Omega)\setminus\bigcup_{i<m}C_i$.
Assign to each $C_i$ the action on $A_i$. The additional error is
at most $\eta$. On the grid formed by the rectangle endpoints, this
control is constant on each interval, with its action measurable at
the left endpoint. After rescaling $\eta$, we thus obtain
a step control
\[
 v_r=\xi_i,\quad r\in(s_i,s_{i+1}],\quad
 s=s_0<\cdots<s_l=T,\quad
 d_{\mathcal U_s}(u,v)<\eta .
\]
Here $\xi_i$ is $\mathcal F_{s_i}^s$-measurable.

For each $i$, put
$s_i^j=\min\{q\in\pi_j:q\geq s_i\},\; 0\leq s_i^j-s_i\leq|\pi_j|.$
Define $v^j$ by keeping $\xi_i$ on $(s_i^j,s_{i+1}^j]$,
omitting empty intervals. Because
$\mathcal F_{s_i}^s\subseteq\mathcal F_{s_i^j}^s$,
we have $v^j\in\mathcal U_s^{\pi_j}$. Outside the union of
the intervals $(s_i,s_i^j]$, $i=1,\ldots,l-1$, the two controls
coincide. Hence
\[
\begin{aligned}
 d_{\mathcal U_s}(v^j,v)&\leq\sum_{i=1}^{l-1}(s_i^j-s_i)
                          \leq(l-1)|\pi_j|,\\
 \inf_{w\in\mathcal U_s^{\pi_j}}d_{\mathcal U_s}(w,u)
 &\leq(l-1)|\pi_j|+\eta .
\end{aligned}
\]
Let $j\to\infty$ and then $\eta\downarrow0$. The result follows
by choosing $u^j$ within $1/j$ of the infimum.
\end{proof}

Combining control approximation with the equicontinuity
in~\eqref{eq:original-cost-equicontinuity} yields the following result.

\begin{theorem}[Convergence of grid value functions]
\label{thm:grid-value-convergence}
Suppose Assumptions~\ref{ass:state-coefficients} and~\ref{ass:costs} hold.
Fix $s\in[0,T)$ and a compact set $\mathcal K\subset\mathbb R^n\times\mathbb R^+$.
For any sequence of deterministic partitions $(\pi_j)$ of $[s,T]$
with $|\pi_j|\to0$,
\begin{equation}
\label{eq:grid-value-convergence}
 \lim_{j\to\infty}\sup_{(x,\lambda)\in\mathcal K}
       \bigl[V^{\pi_j}(s,x,\lambda)-V(s,x,\lambda)\bigr]=0.
\end{equation}
The same holds with $(V^{\pi_j},V)$ replaced by $(V^{M,\pi_j},V^M)$
for fixed $M\geq1$.
\end{theorem}

\begin{proof}
The inclusion
$\mathcal U_s^{\pi_j}\subseteq\mathcal U_s$ gives
$V^{\pi_j}(s,x,\lambda)\geq V(s,x,\lambda)$. Fix $(x,\lambda)$ and $\eta>0$ and take
$u$ with $J(s,x,\lambda;u)\leq V(s,x,\lambda)+\eta$. By
Lemmas~\ref{lem:grid-control-density} and
\ref{lem:feedback-control-stability}, there are
$u^j\in\mathcal U_s^{\pi_j}$ such that
\[
\begin{aligned}
 V(s,x,\lambda)
 &\leq\liminf_j V^{\pi_j}(s,x,\lambda)
 \leq\limsup_j V^{\pi_j}(s,x,\lambda)\\
 &\leq\lim_j J(s,x,\lambda;u^j)=J(s,x,\lambda;u)
 \leq V(s,x,\lambda)+\eta .
\end{aligned}
\]
Let $\eta\downarrow0$ to obtain pointwise convergence.

For uniform convergence on $\mathcal K$, observe that
\[
 |V^{\pi_j}(s,x,\lambda)-V^{\pi_j}(s,x',\mu)|
 \leq\sup_{u\in\mathcal U_s}|J(s,x,\lambda;u)-J(s,x',\mu;u)|.
\]
The right side tends to zero uniformly for $(x,\lambda),(x',\mu)\in\mathcal K$
as $|x-x'|+|\lambda-\mu|\to0$, by~\eqref{eq:original-cost-equicontinuity}
and the cost identification~\eqref{eq:elapsed-cost-identification}.
Choose $\delta>0$ so that both this difference and
$|V(s,x,\lambda)-V(s,x',\mu)|$ are at most $\eta$ when
$|x-x'|+|\lambda-\mu|\leq\delta$. Cover $\mathcal K$ by finitely many
$\delta$-balls with centers $(x_i,\lambda_i)\in\mathcal K$, $1\leq i\leq l$.
For sufficiently large $j$,
\[
 \sup_{(x,\lambda)\in\mathcal K}|V^{\pi_j}(s,x,\lambda)-V(s,x,\lambda)|
 \leq 2\eta+
       \max_{1\leq i\leq l}|V^{\pi_j}(s,x_i,\lambda_i)-V(s,x_i,\lambda_i)|
 \leq3\eta .
\]
This proves~\eqref{eq:grid-value-convergence}. The truncated case follows analogously.
\end{proof}

\subsection{Optimal grid feedback and near-optimal controls}
\label{subsec:grid-bellman-feedback}

Recall that
$\pi=\{s=t_0<t_1<\cdots<t_{n_\pi}=T\}$ and
$\mathcal U_s^\pi$ is defined in~\eqref{eq:grid-control-class}.
For a constant
action $a\in U$ and $\psi\in C_b(\mathbb R^n\times\mathbb R^+)$, define
\[
\begin{aligned}
 P_k^a\psi(x,\lambda)
 &=\mathbb E\psi(X_{t_{k+1}}^{t_k,x,\lambda;a},
                     \Lambda_{t_{k+1}}^{t_k,\lambda}),\\
 c_k(x,\lambda,a)
 &=\mathbb E\int_{t_k}^{t_{k+1}}
 f(r,X_r^{t_k,x,\lambda;a},\Lambda_r^{t_k,\lambda},a)\,\dd r.
\end{aligned}
\]
Use $P_k^{M,a}$ and $c_k^M$ for the corresponding truncated
system.

\begin{lemma}
\label{lem:grid-one-step-continuity}
Suppose Assumptions~\ref{ass:state-coefficients} and~\ref{ass:costs} hold.
Fix $s\in[0,T)$ and a deterministic grid $\pi$ of $[s,T]$.
For $k=0,\ldots,n_\pi-1$ and $\psi\in C_b(\mathbb R^n\times\mathbb R^+)$,
\[
 c_k,\quad \big[(x,\lambda,a)\mapsto P_k^a\psi(x,\lambda)\big]
 \in C_b(\mathbb R^n\times\mathbb R^+\times U).
\]
The same holds for $c_k^M$ and $P_k^{M,a}\psi$, $M\geq1$.
\end{lemma}

\begin{proof}
Let $(x_j,\lambda_j,a_j)\to(x,\lambda,a)$. All initial states
lie in a compact subset of $\mathbb R^n\times\mathbb R^+$. On the common noise space,
\[
\begin{aligned}
 \sup_{t_k\leq r\leq t_{k+1}}
 |X_r^{t_k,x_j,\lambda_j;a_j}-X_r^{t_k,x,\lambda;a}|
 &\leq\sup_{t_k\leq r\leq t_{k+1}}
 |X_r^{t_k,x_j,\lambda_j;a_j}-X_r^{t_k,x,\lambda;a_j}|\\
 &\quad+\sup_{t_k\leq r\leq t_{k+1}}
 |X_r^{t_k,x,\lambda;a_j}-X_r^{t_k,x,\lambda;a}|.
\end{aligned}
\]
With the omitted-mark probability estimate~\eqref{eq:omitted-mark-probability}, we have
\[
\begin{aligned}
 &\mathbb P\left(\sup_{t_k\leq r\leq t_{k+1}}
 |X_r^{t_k,x_j,\lambda_j;a_j}-X_r^{t_k,x,\lambda;a_j}|
 >\varepsilon\right)\\
 &\leq C(2+\lambda_j+\lambda)m(E\setminus E_M)+\mathbb P\left(\sup_{t_k\leq r\leq t_{k+1}}
 |X_r^{M,t_k,x_j,\lambda_j;a_j}-X_r^{M,t_k,x,\lambda;a_j}|
 >\varepsilon\right).
\end{aligned}
\]
For fixed $M$, the last term tends to zero in view of
\eqref{eq:spatial-probability-continuity}, uniformly in the
constant actions. Since $\sup_j\lambda_j<\infty$, we let
$j\to\infty$ and then $M\to\infty$. The second term in the
pathwise bound tends to zero in probability according to
Lemma~\ref{lem:feedback-control-stability}, since
$d_{\mathcal U_{t_k}}(a_j,a)=(T-t_k)d_U(a_j,a)\to0$.
The intensities also converge by~\eqref{eq:spatial-probability-continuity}.
Consequently,
\[
\sup_{t_k\leq r\leq t_{k+1}}
\bigl(|X_r^{t_k,x_j,\lambda_j;a_j}-X_r^{t_k,x,\lambda;a}|
+|\Lambda_r^{t_k,\lambda_j}-\Lambda_r^{t_k,\lambda}|\bigr)
\xrightarrow{\mathbb P}0.
\]
The limiting paths are almost surely bounded, with intensity bounded away from zero.
Every subsequence admits a further subsequence along which the
convergence is almost sure. Since $\psi$ is bounded and continuous,
Assumption~\ref{ass:costs} and dominated convergence imply
\[
\begin{aligned}
 P_k^{a_j}\psi(x_j,\lambda_j)&\longrightarrow P_k^a\psi(x,\lambda),\\
 c_k(x_j,\lambda_j,a_j)&\longrightarrow c_k(x,\lambda,a).
\end{aligned}
\]
The same proof for a fixed truncation uses the corresponding
truncated estimates.
\end{proof}

\begin{theorem}[Optimal grid feedback]
\label{thm:optimal-grid-feedback}
Suppose Assumptions~\ref{ass:state-coefficients} and~\ref{ass:costs} hold.
Fix $s\in[0,T)$ and a deterministic grid $\pi$ of $[s,T]$.
Set $v_{n_\pi}^\pi=h$ and define recursively
\begin{equation}
\label{eq:grid-bellman-recursion}
 v_k^\pi(x,\lambda)=\min_{a\in U}
        \{c_k(x,\lambda,a)+P_k^a v_{k+1}^\pi(x,\lambda)\},
 \quad k=n_\pi-1,\ldots,0.
\end{equation}
Then $v_k^\pi\in C_b(\mathbb R^n\times\mathbb R^+)$ and, for $k<n_\pi$,
there exists a Borel map $\phi_k^\pi:\mathbb R^n\times\mathbb R^+\to U$ such that
\[
 \phi_k^\pi(x,\lambda)\in\operatorname*{arg\,min}_{a\in U}
 \{c_k(x,\lambda,a)+P_k^a v_{k+1}^\pi(x,\lambda)\}.
\]
For every $(x,\lambda)\in\mathbb R^n\times\mathbb R^+$, the feedback
\begin{equation}
\label{eq:optimal-grid-feedback}
 u_r^\pi=\phi_k^\pi(X_{t_k}^{u^\pi},\Lambda_{t_k}),
 \quad t_k<r\leq t_{k+1},
\end{equation}
satisfies
\begin{equation}
\label{eq:grid-feedback-value}
 u^\pi\in\mathcal U_s^\pi,\qquad
 J(s,x,\lambda;u^\pi)=V^\pi(s,x,\lambda)=v_0^\pi(x,\lambda).
\end{equation}
All assertions hold for the truncated system, with the
operators $P_k^{M,a},c_k^M$ and selectors $\phi_k^{M,\pi}$.
\end{theorem}

\begin{proof}
We proceed backwards in~\eqref{eq:grid-bellman-recursion}. Suppose
$v_{k+1}^\pi\in C_b(\mathbb R^n\times\mathbb R^+)$. The function
$F_k(x,\lambda,a)=c_k(x,\lambda,a)+P_k^a v_{k+1}^\pi(x,\lambda)$
is bounded and jointly continuous
(Lemma~\ref{lem:grid-one-step-continuity}). Since $U$ is compact,
the minimum over $a\in U$ is attained. If $(x_j,\lambda_j)\to(x,\lambda)$, then
\[
 |v_k^\pi(x_j,\lambda_j)-v_k^\pi(x,\lambda)|
 \leq\sup_{a\in U}|F_k(x_j,\lambda_j,a)-F_k(x,\lambda,a)|\longrightarrow0,
\]
where the convergence follows from uniform continuity on
the compact set $(\{(x,\lambda)\}\cup\{(x_j,\lambda_j):j\geq1\})\times U$.
Repeating this step from the terminal cost $h$, we also have
$|v_k^\pi(x,\lambda)|\leq(T-t_k)\|f\|_\infty+\|h\|_\infty.$
The minimizing correspondence
$G_k(x,\lambda)=\{a\in U:F_k(x,\lambda,a)=v_k^\pi(x,\lambda)\}$
has nonempty compact values and a closed graph, since $F_k$
and $v_k^\pi$ are continuous. As $\mathbb R^n\times\mathbb R^+$ is Polish and $U$ is
compact metric, the measurable minimum theorem yields a
Borel selector $\phi_k^\pi(x,\lambda)\in G_k(x,\lambda)$
(see \cite{BertsekasShreve1978}) with
\[
 F_k(x,\lambda,\phi_k^\pi(x,\lambda))=v_k^\pi(x,\lambda),\quad (x,\lambda)\in \mathbb R^n\times\mathbb R^+ .
\]

Let $u$ be of the form~\eqref{eq:grid-control-class} and choose a
raw history-measurable version of $\xi_k$. For $\mathbb P$-a.e.
$\omega$, the continuation of $u$ on $(t_k,t_{k+1}]$ agrees almost
everywhere with the constant action $\xi_k(\omega)$.
With terminal function $v_{k+1}^\pi$, \eqref{eq:conditional-intermediate-cost} gives
\begin{equation}
\label{eq:grid-conditional-bellman}
\begin{aligned}
 &\mathbb E\left[\left.
 \int_{t_k}^{t_{k+1}} f(r,X_r^u,\Lambda_r,\xi_k)\,\dd r
            +v_{k+1}^\pi(X_{t_{k+1}}^u,\Lambda_{t_{k+1}})
                \right|\mathcal F_{t_k}^s\right]\\
 &=F_k(X_{t_k}^u,\Lambda_{t_k},\xi_k)
 \geq v_k^\pi(X_{t_k}^u,\Lambda_{t_k}).
\end{aligned}
\end{equation}
Taking expectations and summing over $k$, we obtain
\[
\begin{aligned}
 J(s,x,\lambda;u)
 &=\mathbb E\left[\int_s^T f(r,X_r^u,\Lambda_r,u_r)\,\dd r
                                    +h(X_T^u,\Lambda_T)\right]\\
 &= v_0^\pi(x,\lambda)
        +\sum_{k=0}^{n_\pi-1}
          \mathbb E\big[
           F_k(X_{t_k}^u,\Lambda_{t_k},\xi_k)-v_k^\pi(X_{t_k}^u,\Lambda_{t_k})\big]
 \geq v_0^\pi(x,\lambda).
\end{aligned}
\]

Construct~\eqref{eq:optimal-grid-feedback} recursively, setting
$\xi_k=\phi_k^\pi(X_{t_k}^{u^\pi},\Lambda_{t_k})
\in L^0(\mathcal F_{t_k}^s;U)$ and solving the state equation on
$(t_k,t_{k+1}]$ with this action. Proposition~\ref{prop:state-wellposedness},
with localization of the random initial state, yields existence
and pathwise uniqueness on each interval. Thus $u^\pi\in\mathcal U_s^\pi$,
without any continuity requirement on the selectors. Under this control
the last inequality in~\eqref{eq:grid-conditional-bellman}
holds with equality at every step, so
$J(s,x,\lambda;u^\pi)=v_0^\pi(x,\lambda).$
Together with the lower bound, this proves~\eqref{eq:grid-feedback-value}.
For the truncated problem the coefficients satisfy the same
assumptions, and the argument is unchanged.
\end{proof}

Corollary~\ref{cor:observation-value-equivalence} shows that observing
the rejected Poisson points does not improve the value.
For a fixed initial intensity $\lambda$, let $\mathbb G^{s,\lambda}$ be the usual augmentation of the filtration
generated by the Brownian increments and the accepted marked
measure $N^{s,\lambda}$ after $s$. Write
$\mathcal U_s^{\mathrm{obs},\lambda}$ for its predictable
$U$-valued controls and
\[
 V_{\mathrm{obs}}(s,x,\lambda)
       =\inf_{u\in\mathcal U_s^{\mathrm{obs},\lambda}}J(s,x,\lambda;u).
\]

\begin{corollary}
\label{cor:observation-value-equivalence}
Suppose Assumptions~\ref{ass:state-coefficients} and~\ref{ass:costs} hold.
For every $(s,x,\lambda)\in[0,T]\times \mathbb R^n\times\mathbb R^+$,
\[
 V_{\mathrm{obs}}(s,x,\lambda)=V(s,x,\lambda).
\]
\end{corollary}

\begin{proof}
The inclusion $\mathbb G^{s,\lambda}\subseteq\mathbb F^s$
gives $V\leq V_{\mathrm{obs}}$. The intensity is
$\mathbb G^{s,\lambda}$-adapted by~\eqref{eq:intensity-explicit},
and the Brownian increments after the initial time define a Brownian
motion in this smaller filtration. We can therefore construct the
feedback~\eqref{eq:optimal-grid-feedback} recursively: the action at
$t_k$ is a Borel function of its adapted state, and the solution
on the next interval is obtained by interlacing diffusions
driven by $W$ at the accepted arrivals of $N^{s,\lambda}$,
as in Proposition~\ref{prop:state-wellposedness}.
Accordingly, the feedback belongs to $\mathcal U_s^{\mathrm{obs},\lambda}$.
By~\eqref{eq:grid-feedback-value}, for every partition $\pi$,
\[
 V(s,x,\lambda)\leq V_{\mathrm{obs}}(s,x,\lambda)
       \leq J(s,x,\lambda;u^\pi)=V^\pi(s,x,\lambda).
\]
Apply Theorem~\ref{thm:grid-value-convergence}; the case $s=T$
follows from the terminal condition.
\end{proof}

The feedback from the truncated grid problem can be used directly
in the original system. The two feedback controls then need not
be the same processes, since their sampled states may
differ. We compare the closed-loop systems until the first
omitted mark.

Fix $s\in[0,T)$, $M\geq1$ and a deterministic grid $\pi$ of $[s,T]$.
For Borel maps $\phi_k^{M,\pi}:\mathbb R^n\times\mathbb R^+\to U$,
$k=0,\ldots,n_\pi-1$, define $u^{M,\pi}$ in the truncated system and
$\widehat u^{M,\pi}$ in the original system by
\begin{equation}
\label{eq:closed-loop-feedback-pair}
\begin{aligned}
 u_r^{M,\pi}
 &=\phi_k^{M,\pi}(X_{t_k}^{M,u^{M,\pi}},\Lambda_{t_k}),\\
 \widehat u_r^{M,\pi}
 &=\phi_k^{M,\pi}(X_{t_k}^{\widehat u^{M,\pi}},\Lambda_{t_k}),
 \quad t_k<r\leq t_{k+1}.
\end{aligned}
\end{equation}
Both systems use the same $W,\Pi$ and initial condition.
In~\eqref{eq:optimal-grid-feedback} and~\eqref{eq:closed-loop-feedback-pair},
the selectors are the same for all $(x,\lambda)$, but the induced controls
may depend on $(x,\lambda)$.
Unless otherwise specified, $\phi_k^{M,\pi}$ are the minimizing
selectors of Theorem~\ref{thm:optimal-grid-feedback} for the truncated problem.
Recall $\tau_M^{\mathrm{om}}$ from the proof of
Proposition~\ref{prop:uniform-cost-approximation} and set
$p_M(s,\lambda)=\mathbb P(A_M)=\mathbb P(\tau_M^{\mathrm{om}}\leq T)$.

\begin{lemma}
\label{lem:closed-loop-truncation}
Suppose Assumptions~\ref{ass:state-coefficients} and~\ref{ass:costs} hold.
Fix $s\in[0,T)$, $M\geq1$ and a deterministic grid $\pi$ of $[s,T]$.
For any common family of Borel maps in~\eqref{eq:closed-loop-feedback-pair}
and any $(x,\lambda)\in\mathbb R^n\times\mathbb R^+$,
\begin{equation}
\label{eq:closed-loop-truncation-error}
 |J(s,x,\lambda;\widehat u^{M,\pi})
          -J^M(s,x,\lambda;u^{M,\pi})|
 \leq 2B p_M(s,\lambda).
\end{equation}
\end{lemma}

\begin{proof}
For $0\leq k\leq n_\pi$, set
$A_{M,k}=\{\tau_M^{\mathrm{om}}\leq t_k\}\in\mathcal F_{t_k}^s$,
so $A_{M,n_\pi}=A_M$. The intensities coincide throughout, and the
initial states agree. For $0\leq k<n_\pi$, suppose inductively that
$X_{t_k}^{M,u^{M,\pi}}=X_{t_k}^{\widehat u^{M,\pi}}$ on $A_{M,k}^c$.
On this event, the common selector gives
\[
 \widehat u_r^{M,\pi}
 =\phi_k^{M,\pi}(X_{t_k}^{\widehat u^{M,\pi}},\Lambda_{t_k})
 =\phi_k^{M,\pi}(X_{t_k}^{M,u^{M,\pi}},\Lambda_{t_k})
 =u_r^{M,\pi},
 \quad t_k<r\leq t_{k+1}.
\]
By pathwise uniqueness and the common retained jump updates,
$X_r^{\widehat u^{M,\pi}}=X_r^{M,u^{M,\pi}}$ on $A_{M,k}^c$ for
$t_k\leq r\leq t_{k+1}$ with $r<\tau_M^{\mathrm{om}}$.
Since $A_{M,k+1}^c\subseteq A_{M,k}^c$, induction yields equality of
the states and actions on $A_M^c$. Hence~\eqref{eq:common-cost-bound}
gives~\eqref{eq:closed-loop-truncation-error}.
\end{proof}

Combining grid approximation and closed-loop truncation yields our third main result.

\begin{theorem}[Joint approximation and feedback performance]
\label{thm:near-optimal-feedback-performance}
Suppose Assumptions~\ref{ass:state-coefficients} and~\ref{ass:costs} hold.
Fix $s\in[0,T)$, $M\geq1$, a deterministic grid $\pi$ of $[s,T]$ and a compact set $\mathcal K\subset \mathbb R^n\times\mathbb R^+$, and put
\[
 \lambda_{\mathcal K}=\sup_{(x,\lambda)\in\mathcal K}\lambda,
 \quad
 \omega_{\mathcal K}(\pi)=
        \sup_{(x,\lambda)\in\mathcal K}
              [V^\pi(s,x,\lambda)-V(s,x,\lambda)] .
\]
Then
\begin{equation}
\label{eq:joint-grid-truncation-approximation}
 \sup_{(x,\lambda)\in\mathcal K}|V^{M,\pi}(s,x,\lambda)-V(s,x,\lambda)|
 \leq 2BC(1+\lambda_{\mathcal K})m(E\setminus E_M)
                   +\omega_{\mathcal K}(\pi).
\end{equation}
For the minimizing selectors in~\eqref{eq:closed-loop-feedback-pair}
and every $(x,\lambda)\in\mathbb R^n\times\mathbb R^+$,
\begin{equation}
\label{eq:near-optimal-feedback-performance}
 0\leq J(s,x,\lambda;\widehat u^{M,\pi})-V(s,x,\lambda)
 \leq 4BC(1+\lambda)m(E\setminus E_M)
               +V^\pi(s,x,\lambda)-V(s,x,\lambda).
\end{equation}
In particular, along any sequence with $M_j\to\infty$ and
$|\pi_j|\to0$,
\[
\begin{aligned}
 &\sup_{(x,\lambda)\in\mathcal K}|V^{M_j,\pi_j}(s,x,\lambda)-V(s,x,\lambda)|
                  \longrightarrow0,\\
 &\sup_{(x,\lambda)\in\mathcal K}
    [J(s,x,\lambda;\widehat u^{M_j,\pi_j})-V(s,x,\lambda)]
                  \longrightarrow0 .
\end{aligned}
\]
More generally, if the Borel maps in~\eqref{eq:closed-loop-feedback-pair}
satisfy $J^M(s,x,\lambda;u^{M,\pi})\leq V^{M,\pi}(s,x,\lambda)+\varepsilon$
for some $\varepsilon\geq0$, then~\eqref{eq:near-optimal-feedback-performance}
holds with $\varepsilon$ added to the upper bound.
\end{theorem}

\begin{proof}
The cost comparison in Proposition~\ref{prop:uniform-cost-approximation}
is uniform over all predictable controls. Restricting it to
$\mathcal U_s^\pi$ and using~\eqref{eq:omitted-mark-probability},
we have
\begin{equation}
\label{eq:grid-value-truncation}
\begin{aligned}
 |V^{M,\pi}(s,x,\lambda)-V^\pi(s,x,\lambda)|
 &\leq\sup_{u\in\mathcal U_s^\pi}
                     |J^M(s,x,\lambda;u)-J(s,x,\lambda;u)|\\
 &\leq2B p_M(s,\lambda)\\
 &\leq2BC(1+\lambda)m(E\setminus E_M).
\end{aligned}
\end{equation}
By~\eqref{eq:grid-value-truncation} and the definitions of
$\lambda_{\mathcal K}$ and $\omega_{\mathcal K}(\pi)$,
the triangle inequality gives~\eqref{eq:joint-grid-truncation-approximation}.
For the feedback performance bound, we combine
\eqref{eq:grid-feedback-value} for the truncated problem with
\eqref{eq:closed-loop-truncation-error} in
Lemma~\ref{lem:closed-loop-truncation} and~\eqref{eq:grid-value-truncation}:
\[
\begin{aligned}
 &J(s,x,\lambda;\widehat u^{M,\pi})-V(s,x,\lambda)\\
 &= J(s,x,\lambda;\widehat u^{M,\pi})
       -J^M(s,x,\lambda;u^{M,\pi})\\
 &\quad+V^{M,\pi}(s,x,\lambda)-V^\pi(s,x,\lambda)
       +V^\pi(s,x,\lambda)-V(s,x,\lambda)\\
 &\leq4B p_M(s,\lambda)+V^\pi(s,x,\lambda)-V(s,x,\lambda)\\
 &\leq4BC(1+\lambda)m(E\setminus E_M)
                 +V^\pi(s,x,\lambda)-V(s,x,\lambda).
\end{aligned}
\]
The lower bound follows from admissibility of
$\widehat u^{M,\pi}$, established by the grid construction in
Theorem~\ref{thm:optimal-grid-feedback}, and~\eqref{eq:value-function}. If the truncated feedback is only
$\varepsilon$-optimal, the same decomposition includes the
additional term $J^M(s,x,\lambda;u^{M,\pi})-V^{M,\pi}(s,x,\lambda)
\leq\varepsilon$. Finally,
$m(E\setminus E_{M_j})\to0$ and
$\omega_{\mathcal K}(\pi_j)\to0$ by
Theorem~\ref{thm:grid-value-convergence}.
\end{proof}

Under the present assumptions, the grid approximation error
converges to zero, but no rate in $|\pi|$ is specified. The
state transition operators are not numerically discretized.

\section{A Heavy-Tailed Example}
\label{sec:heavy-tailed-example}

In this example, the state is one-dimensional ($n=d=1$).
Fix $\kappa,\sigma_0,\sigma_1>0$ and $\eta\in(0,1)$. Take
$U=[0,1]$, $E=[1,\infty)$ and
$m(\dd z)=\eta z^{-1-\eta}\mathbf1_{[1,\infty)}(z)\,\dd z.$
With $N$ and $\Lambda$ as in~\eqref{eq:hawkes-model}, consider
\begin{equation}
\label{eq:example-state}
 \dd X_t=(-\kappa X_{t-}+u_t)\,\dd t
 +(\sigma_0+\sigma_1u_t)\,\dd W_t
 +\int_E(1+u_t)z\,N(\dd t,\dd z),\quad X_s=x .
\end{equation}
The coefficients satisfy Assumption~\ref{ass:state-coefficients}
with $\rho(z)=2z$, although $\int_E\rho(z)m(\dd z)=\infty$.
Choose
\begin{equation}
\label{eq:example-costs}
 f(t,x,\lambda,u)=\frac{x^2}{1+x^2}+\frac{\lambda}{1+\lambda}+u^2~\text{and}~
 h(x,\lambda)=\frac{x^2}{1+x^2}+\frac{\lambda}{1+\lambda}.
\end{equation}
Since $0\leq f\leq3$ and $0\leq h\leq2$, Assumption~\ref{ass:costs}
also holds.

The integrating factor method applied to~\eqref{eq:example-state} gives
\begin{equation}
\label{eq:example-variation-constants}
\begin{aligned}
 X_t^u=&e^{-\kappa(t-s)}x+
 \int_s^t e^{-\kappa(t-r)}u_r\,\dd r+\int_s^t e^{-\kappa(t-r)}(\sigma_0+\sigma_1u_r)\,\dd W_r\\
 &+\sum_{s<S_j\leq t}e^{-\kappa(t-S_j)}(1+u_{S_j})Z_j
 =:A_t^u+P_t^u,
\end{aligned}
\end{equation}
where $P_t^u$ is the jump sum and $A_t^u$ is the sum of
the preceding three terms. Since $0\leq u\leq1$, we use the BDG inequality for the
integral with integrand $e^{\kappa(r-s)}(\sigma_0+\sigma_1u_r)$
when $p\geq2$, and Jensen's inequality when $0<p<2$. Thus
\[
 \sup_{u\in\mathcal U_s}\mathbb E\sup_{s\leq t\leq T}|A_t^u|^p
 \leq C(1+|x|^p),\quad p>0.
\]
For $s<T$, the lower bound in~\eqref{eq:intensity-explicit}
ensures $\mathbb P(S_1\leq T)>0$. On $\{S_1\leq T\}$, the conditional
law of $Z_1$ given the arrival times is $m$. Hence, for $p\geq\eta$,
\[
\begin{aligned}
 \mathbb E(P_T^u)^p
 &\geq e^{-p\kappa(T-s)}
 \mathbb P(S_1\leq T)\int_E z^pm(\dd z)=\infty,\\
 (P_T^u)^p&\leq C(|X_T^u|^p+|A_T^u|^p).
\end{aligned}
\]
Therefore $\mathbb E|X_T^u|^p=\infty$ for every $p\geq\eta$.
In contrast, when $0<p<\eta$, the compensation identity~\eqref{eq:hawkes-compensation-formula} yields
\[
 \mathbb E\sup_{s\leq t\leq T}(P_t^u)^p
 \leq2^p\mathbb E\int_{(s,T]\times E}z^pN(\dd t,\dd z)
=2^p\frac{\eta}{\eta-p}\mathbb E N_T\leq C(1+\lambda).
\]
In particular, the exact moment threshold is
\begin{equation}
\label{eq:example-infinite-moments}
 \mathbb E|X_T^u|^p<\infty
 \quad\Longleftrightarrow\quad 0<p<\eta
 \quad(p>0,\ s<T,\ u\in\mathcal U_s).
\end{equation}

For $M\geq2$, $E_M=[1,M/2]$ and $q_M=m(E\setminus E_M)=(2/M)^\eta$.
Since the two equations share $W,N,u$, we deduce from~\eqref{eq:example-variation-constants} that
\[
 X_T^u-X_T^{M,u}
 =\sum_{s<S_j\leq T}e^{-\kappa(T-S_j)}(1+u_{S_j})Z_j
 \mathbf1_{\{Z_j>M/2\}} .
\]
For $s<T$, $M\geq2$ and $p\geq\eta$, the first arrival alone
gives the lower bound
\begin{equation}
\label{eq:example-state-error-infinite}
 \mathbb E|X_T^u-X_T^{M,u}|^p
 \geq e^{-p\kappa(T-s)}\mathbb P(S_1\leq T)
 \int_{M/2}^\infty z^pm(\dd z)=\infty.
\end{equation}

In contrast, the cost error is finite and tends to zero.
Let $H=T-s$, $d_0=\beta-\alpha$ and
$K_T(s,\lambda)=\mathbb E N_T=\int_s^T\mathbb E\Lambda_r\,\dd r$.
Taking expectations in~\eqref{eq:hawkes-model} and integrating
the solution of the resulting linear equation, we obtain
\begin{equation}
\label{eq:example-expected-count}
 K_T(s,\lambda)=
 \begin{cases}
 \displaystyle\lambda\frac{e^{d_0H}-1}{d_0}
 +\frac{\alpha\lambda_\infty}{d_0^2}(e^{d_0H}-1-d_0H),
 &d_0\ne0,\\[2mm]
 \displaystyle\lambda H+\frac12\alpha\lambda_\infty H^2,&d_0=0.
 \end{cases}
\end{equation}
For $A_M=\{N((s,T]\times(E\setminus E_M))\geq1\}$,
\[
 p_M(s,\lambda)=\mathbb P(A_M)\leq K_T(s,\lambda)q_M
\]
by~\eqref{eq:omitted-mark-probability}, with $K_T(s,\lambda)$
given explicitly in~\eqref{eq:example-expected-count}. On $A_M^c$ the original
and truncated states agree, and the intensity and control costs
cancel for the same $u$. As $x^2/(1+x^2)\in[0,1]$,
\begin{equation}
\label{eq:example-truncation-error}
\begin{aligned}
 |V^M(s,x,\lambda)-V(s,x,\lambda)|
 &\leq\sup_{u\in\mathcal U_s}|J^M(s,x,\lambda;u)-J(s,x,\lambda;u)|\\
 &\leq(H+1)\mathbb P(A_M)
 \leq(H+1)K_T(s,\lambda)(2/M)^\eta.
\end{aligned}
\end{equation}

For the feedback $\widehat u^{M,\pi}$ in~\eqref{eq:closed-loop-feedback-pair}, state and control costs agree on $A_M^c$, while the intensity costs always agree. On $A_M$ each of the state and
squared-action costs can differ by at most one. Thus
\[
 |J(s,x,\lambda;\widehat u^{M,\pi})
 -J^M(s,x,\lambda;u^{M,\pi})|
 \leq(2H+1)\mathbb P(A_M).
\]
Since $|V^{M,\pi}-V^\pi|(s,x,\lambda)\leq(H+1)\mathbb P(A_M)$
from~\eqref{eq:example-truncation-error}, and
$J^M(s,x,\lambda;u^{M,\pi})=V^{M,\pi}(s,x,\lambda)$,
\begin{equation}
\label{eq:example-grid-feedback-performance}
\begin{aligned}
 0&\leq J(s,x,\lambda;\widehat u^{M,\pi})-V(s,x,\lambda)\\
 &\leq(3H+2)\mathbb P(A_M)+V^\pi(s,x,\lambda)-V(s,x,\lambda)\\
 &\leq(3H+2)K_T(s,\lambda)(2/M)^\eta
       +V^\pi(s,x,\lambda)-V(s,x,\lambda).
\end{aligned}
\end{equation}
This illustrates Theorem~\ref{thm:near-optimal-feedback-performance}:
by virtue of Theorem~\ref{thm:grid-value-convergence}, the feedback is
asymptotically optimal, locally uniformly in $(x,\lambda)$ at fixed $s$,
as $M\to\infty$ and $|\pi|\to0$.
In view of~\eqref{eq:example-infinite-moments}
and~\eqref{eq:example-state-error-infinite}, neither the original
state nor the state error has a finite first moment, whereas the
cost error vanishes as $M\to\infty$.

\begin{remark}
Keep~\eqref{eq:example-state} and~\eqref{eq:example-costs}, but
take $E=[e,\infty)$ and $m(\dd z)=\dd z/[z(\log z)^2]$.
This is a probability measure with
\[
 \int_e^\infty z^pm(\dd z)=\infty\quad(p>0),\quad
 m(E\setminus E_M)=\frac{1}{\log(M/2)}\quad(M\geq2e).
\]
The argument following~\eqref{eq:example-variation-constants}
now yields $\mathbb E|X_T^u|^p=\infty$ for every $p>0$, $s<T$
and $u\in\mathcal U_s$. Nevertheless,
\eqref{eq:example-truncation-error} and~\eqref{eq:example-grid-feedback-performance}
hold with $(2/M)^\eta$ replaced by $1/\log(M/2)$.
\end{remark}


\begin{thebibliography}{99}

\bibitem{AitSahaliaCachoDiazLaeven2015}
Y.~A\"it-Sahalia, J.~Cacho-Diaz and R.J.A.~Laeven,
Modeling financial contagion using mutually exciting jump processes.
\emph{J. Financ. Econ.} \textbf{117} (2015) 585--606.

\bibitem{AitSahaliaHurd2016}
Y.~A\"it-Sahalia and T.R.~Hurd,
Portfolio choice in markets with contagion.
\emph{J. Financ. Econom.} \textbf{14} (2016) 1--28.

\bibitem{Applebaum2009}
D.~Applebaum,
\emph{L\'evy Processes and Stochastic Calculus}, 2nd ed.
Cambridge University Press, Cambridge (2009).

\bibitem{AzevedoPinheiroWeber2014}
N.~Azevedo, D.~Pinheiro and G.-W.~Weber,
Dynamic programming for a Markov-switching jump-diffusion.
\emph{J. Comput. Appl. Math.} \textbf{267} (2014) 1--19.

\bibitem{Bacry2015}
E.~Bacry, I.~Mastromatteo and J.-F.~Muzy,
Hawkes processes in finance.
\emph{Mark. Microstruct. Liq.} \textbf{1} (2015) 1550005.

\bibitem{BayraktarKara2023}
E.~Bayraktar and A.D.~Kara,
Approximate Q learning for controlled diffusion processes and its near optimality.
\emph{SIAM J. Math. Data Sci.} \textbf{5} (2023) 615--638.

\bibitem{BensoussanChevalierRoignant2024}
A.~Bensoussan and B.~Chevalier-Roignant,
Stochastic control for diffusions with self-exciting jumps: An overview.
\emph{Math. Control Relat. Fields} \textbf{14} (2024) 1452--1476.

\bibitem{BertsekasShreve1978}
D.P.~Bertsekas and S.E.~Shreve,
\emph{Stochastic Optimal Control: The Discrete-Time Case}.
Academic Press, New York (1978).

\bibitem{BondiPriola2024}
A.~Bondi and E.~Priola,
Regular stochastic flow and dynamic programming principle for jump diffusions.
Preprint, arXiv:2307.16871v3 (2024).

\bibitem{BonnansGianattiSilva2019}
J.F.~Bonnans, J.~Gianatti and F.J.~Silva,
On the time discretization of stochastic optimal control problems:
The dynamic programming approach.
\emph{ESAIM Control Optim. Calc. Var.} \textbf{25} (2019) 63.

\bibitem{BouchardTouzi2011}
B.~Bouchard and N.~Touzi,
Weak dynamic programming principle for viscosity solutions.
\emph{SIAM J. Control Optim.} \textbf{49} (2011) 948--962.

\bibitem{BremaudMassoulie1996}
P.~Br\'emaud and L.~Massouli\'e,
Stability of nonlinear Hawkes processes.
\emph{Ann. Probab.} \textbf{24} (1996) 1563--1588.

\bibitem{ChenGuo2013}
Y.-S.A.~Chen and X.~Guo,
Impulse control of multidimensional jump diffusions in finite time horizon.
\emph{SIAM J. Control Optim.} \textbf{51} (2013) 2638--2663.

\bibitem{Cui2020}
L.~Cui, A.G.~Hawkes and H.~Yi,
An elementary derivation of moments of Hawkes processes.
\emph{Adv. in Appl. Probab.} \textbf{52} (2020) 102--137.

\bibitem{DelattreFournierHoffmann2016}
S.~Delattre, N.~Fournier and M.~Hoffmann,
Hawkes processes on large networks.
\emph{Ann. Appl. Probab.} \textbf{26} (2016) 216--261.

\bibitem{DiGirolamiEtAl2026}
C.~Di Girolami, M.~Ga\"igi, V.~Ly Vath and S.~Scotti,
Dam management in the era of climate change.
\emph{Math. Finance} \textbf{36} (2026) 870--895.

\bibitem{Dirksen2014}
S.~Dirksen,
It\^o isomorphisms for $L^p$-valued Poisson stochastic integrals.
\emph{Ann. Probab.} \textbf{42} (2014) 2595--2643.

\bibitem{EyjolfssonDahl2026}
H.~Eyjolfsson and K.R.~Dahl,
Stochastic control with self-exciting processes.
Preprint, arXiv:2605.12035 (2026).

\bibitem{FlemingSoner2006}
W.H.~Fleming and H.M.~Soner,
\emph{Controlled Markov Processes and Viscosity Solutions}, 2nd ed.
Springer, New York (2006).

\bibitem{GaigiLyVathScotti2025}
M.~Ga\"igi, V.~Ly Vath and S.~Scotti,
Optimal harvesting under uncertain environment with clusters of catastrophes.
\emph{J. Econom. Dynam. Control} \textbf{179} (2025) 105165.

\bibitem{GoldysWu2016}
B.~Goldys and W.~Wu,
Dynamic programming principle for stochastic control problems driven by
general L\'evy noise.
\emph{Stoch. Anal. Appl.} \textbf{34} (2016) 1083--1093.

\bibitem{Hawkes1971}
A.G.~Hawkes,
Spectra of some self-exciting and mutually exciting point processes.
\emph{Biometrika} \textbf{58} (1971) 83--90.

\bibitem{HawkesOakes1974}
A.G.~Hawkes and D.~Oakes,
A cluster process representation of a self-exciting process.
\emph{J. Appl. Probab.} \textbf{11} (1974) 493--503.

\bibitem{Ishikawa2004}
Y.~Ishikawa,
Optimal control problem associated with jump processes.
\emph{Appl. Math. Optim.} \textbf{50} (2004) 21--65.

\bibitem{JakobsenPicarelliReisinger2019}
E.R.~Jakobsen, A.~Picarelli and C.~Reisinger,
Improved order 1/4 convergence for piecewise constant policy approximation of stochastic control problems.
\emph{Electron. Commun. Probab.} \textbf{24} (2019) Paper No.~59, 1--10.

\bibitem{JiaOuyangZhang2026}
Y.~Jia, D.~Ouyang and Y.~Zhang,
Accuracy of discretely sampled stochastic policies in continuous-time reinforcement learning.
\emph{SIAM J. Control Optim.} \textbf{64} (2026) 1889--1929.

\bibitem{Kallenberg2021}
O.~Kallenberg, \emph{Foundations of Modern Probability}, 3rd ed.
Springer, Cham (2021).

\bibitem{KaraRaginskyYuksel2022}
A.D.~Kara, M.~Raginsky and S.~Y\"uksel,
Robustness to incorrect models and data-driven learning in average-cost optimal stochastic control.
\emph{Automatica} \textbf{139} (2022) 110179.

\bibitem{KhabouCoutin2026}
M.~Khabou and L.~Coutin,
The functional discrete-time approximation of marked Hawkes risk processes.
\emph{Adv. in Appl. Probab.} \textbf{58} (2026) 1276--1317.

\bibitem{Krylov1999}
N.V.~Krylov,
Approximating value functions for controlled degenerate diffusion processes by using piece-wise constant policies.
\emph{Electron. J. Probab.} \textbf{4} (1999) Paper No.~2, 1--19.

\bibitem{LiuWei2026}
L.~Liu and Q.~Wei,
Reflected stochastic recursive control problems with jumps:
Dynamic programming and stochastic verification theorems.
\emph{ESAIM Control Optim. Calc. Var.} \textbf{32} (2026) 36.

\bibitem{Moon2022}
J.~Moon,
State and control path-dependent stochastic optimal control with jumps.
\emph{IEEE Trans. Automat. Control} \textbf{67} (2022) 4555--4567.

\bibitem{MoonBasar2022}
J.~Moon and T.~Ba\c{s}ar,
Dynamic programming and a verification theorem for the recursive stochastic control problem of jump-diffusion models with random coefficients.
\emph{IEEE Trans. Automat. Control} \textbf{67} (2022) 6474--6488.

\bibitem{OksendalSulem2019}
B.~\O{}ksendal and A.~Sulem,
\emph{Applied Stochastic Control of Jump Diffusions}, 3rd ed.
Springer, Cham (2019).

\bibitem{Pham1998}
H.~Pham,
Optimal stopping of controlled jump diffusion processes:
A viscosity solution approach.
\emph{J. Math. Syst. Estim. Control} \textbf{8} (1998) no.~1, 1--27.

\bibitem{Pham2009}
H.~Pham,
\emph{Continuous-time Stochastic Control and Optimization
with Financial Applications}.
Springer, Berlin, Heidelberg (2009).

\bibitem{Pragarauskas1978}
H.~Pragarauskas,
Control of the solution of a stochastic equation
with discontinuous trajectories.
\emph{Lith. Math. J.} \textbf{18} (1978) 100--114.

\bibitem{SakhandaRicaldeGuerrero2026}
D.~Sakhanda and J.H.~Ricalde-Guerrero,
Stochastic optimal control of Hawkes jump-diffusion systems.
Preprint, arXiv:2608.29473 (2026).

\bibitem{SongYinZhu2012}
Q.~Song, G.G.~Yin and C.~Zhu,
Optimal switching with constraints and utility maximization of an indivisible market.
\emph{SIAM J. Control Optim.} \textbf{50} (2012) 629--651.

\bibitem{SongZhu2016}
Q.~Song and C.~Zhu,
On singular control problems with state constraints and regime-switching:
A viscosity solution approach.
\emph{Automatica} \textbf{70} (2016) 66--73.

\bibitem{Yushkevich1980}
A.A.~Yushkevich,
On reducing a jump controllable Markov model to a model with discrete time.
\emph{Theory Probab. Appl.} \textbf{25} (1980) 58--69.

\bibitem{Zalinescu2011}
A.~Z\u{a}linescu,
Hamilton--Jacobi--Bellman equations associated to symmetric stable processes.
\emph{An. \c{S}tiin\c{t}. Univ. Al. I. Cuza Ia\c{s}i. Mat. (N.S.)} \textbf{57} (2011) 163--196.

\bibitem{ZhangElliottSiu2012}
X.~Zhang, R.J.~Elliott and T.K.~Siu,
A stochastic maximum principle for a Markov regime-switching
jump-diffusion model and its application to finance.
\emph{SIAM J. Control Optim.} \textbf{50} (2012) 964--990.

\end{thebibliography}
\end{document}